\documentclass[12pt,dvipsnames]{amsart}
\usepackage[T1]{fontenc}
\usepackage[utf8]{inputenc}
\usepackage{amsmath,amssymb,mathtools,nccmath,mathrsfs}
\usepackage{mleftright}
\mleftright
\usepackage{fullpage}
\usepackage{booktabs,array,enumitem,graphicx,needspace}
\usepackage{xcolor}
\usepackage{lmodern}
\usepackage[sc]{mathpazo}
\usepackage[colorlinks=true]{hyperref}
\hypersetup{pdftitle={Alternating sign matrices and alternating sign triangles with prescribed zero boundaries},pdfauthor={Moritz Gangl},pdfsubject={Alternative proof using antisymmetrization and Fibonacci determinant polynomials}}
\newtheorem{theorem}{Theorem}[section]
\newtheorem{proposition}[theorem]{Proposition}
\newtheorem{lemma}[theorem]{Lemma}
\newtheorem{corollary}[theorem]{Corollary}
\newtheorem{definition}[theorem]{Definition}

\DeclareMathOperator{\CT}{CT}
\DeclareMathOperator{\ASym}{ASym}
\DeclareMathOperator{\sgn}{sgn}
\newcommand{\ASM}{\mathsf{ASM}}
\newcommand{\AST}{\mathsf{AST}}
\newcommand{\Lcut}{T_{L}}
\newcommand{\Rcut}{T_{R}}
\newcommand{\Q}{\mathbb Q}
\newcommand{\splitdelimited}[4]{%
  #1\vphantom{#3}#2\right.\\
  \left.\vphantom{#2}#3#4}
\setlist[enumerate]{label=\textup{(\roman*)},leftmargin=2em}
\setlist[itemize]{leftmargin=2em}
\renewcommand{\le}{\leqslant}
\renewcommand{\ge}{\geqslant}

\title[ASMs and ASTs with prescribed zero boundaries]{Alternating sign matrices and alternating sign triangles with prescribed zero boundaries}
\author{Moritz Gangl}
\subjclass[2020]{05A15, 05A19, 15A15}
\keywords{Alternating sign matrices, alternating sign triangles, monotone triangles, constant terms, complementary minors, Gog pentagons, Magog pentagons}
\begin{document}
\nocite{*}
\raggedbottom
\begin{abstract}
Ayyer, Behrend and Fischer proved that there is the same number of
alternating sign matrices as there is of alternating sign triangles
of a given order. We prove a refinement of this result: the number
of matrices with prescribed all-zero triangular corners at the top
left and top right is equal to the number of triangles with prescribed
all-zero columns at the left and right. Consequently, the maximal
sizes of these corners and the numbers of consecutive all-zero columns
have the same joint distribution.

This proves the specialization of
Behrend's conjecture in which the number of $-1$'s and the inversion
statistic are not taken into account. Up to reflection and the known
boundary cases, this specialization is equivalent to the author's earlier
conjecture on the equinumerosity of Gog and Magog pentagons, a refinement of
Zeilberger's famous Lemma~1 on \mbox{Gog and Magog trapezoids}.

The proof starts from Fischer's
constant term formula for truncated monotone triangles and the author's
determinantal formula for alternating sign pentagons. We derive an identity
relating complementary maximal minors of two coefficient matrices. It holds for
each choice of columns separately, so one may assign an arbitrary
weight to each minor. Together with Littlewood's identity, it yields
constant terms in the same number of variables for both counts.
We then average over permutations and the substitutions
$x_i\mapsto1-x_i$ to~conclude~the~proof.
\end{abstract}
\maketitle
\setcounter{tocdepth}{1}
\section{Introduction}
An \emph{alternating sign matrix} (ASM) of order $n$ is an $n\times n$
matrix with entries in $\left\{-1,0,1\right\}$ whose nonzero entries alternate in
each row and column, starting and ending with $1$. For example,
\begin{equation*}
A=\left(\begin{array}{rrrrrrrrr}
\underline{0} & \underline{0} & 0 & 1 & 0 & 0 & \overline{0} & \overline{0} & \overline{0} \\
\underline{0} & 1 & 0 & -1 & 0 & 0 & 1 & \overline{0} & \overline{0} \\
0 & 0 & 0 & 1 & 0 & 0 & -1 & 1 & \overline{0} \\
0 & 0 & 1 & -1 & 1 & 0 & 0 & 0 & 0 \\
1 & -1 & 0 & 1 & -1 & 0 & 1 & 0 & 0 \\
0 & 1 & 0 & -1 & 0 & 1 & 0 & 0 & 0 \\
0 & 0 & 0 & 0 & 1 & 0 & 0 & -1 & 1 \\
0 & 0 & 0 & 1 & 0 & 0 & 0 & 0 & 0 \\
0 & 0 & 0 & 0 & 0 & 0 & 0 & 1 & 0
\end{array}\right).
\end{equation*}

We write $\ASM_n$ for the set of ASMs of order $n$. In the example,
the underlined and overlined zeros form upper corners of side lengths
$2$ and $3$, respectively.

An \emph{alternating sign triangle} (AST) of order $n$ is an array
$D=\left(d_{i,j}\right)_{1\le i\le n,\ i\le j\le 2n-i}$ with $n$ centered rows of
lengths $2n-1,2n-3,\ldots,1$ and entries in $\left\{-1,0,1\right\}$.
The nonzero entries alternate in each row and column, every row has
sum one, and the topmost nonzero entry in each nonzero column is $1$.
For example,
\begin{equation*}
\setlength{\arraycolsep}{3pt}
D=\begin{array}{rrrrrrrrrrrrrrrrr}
\underline{0} & \underline{0} & 0 & 0 & 1 & 0 & 0 & 0 & 0 & 0 & 0 & 0 & 0 & 0 & \overline{0} & \overline{0} & \overline{0} \\
 & \underline{0} & 1 & 0 & -1 & 0 & 0 & 0 & 0 & 0 & 1 & 0 & 0 & 0 & \overline{0} & \overline{0} &  \\
 &  & 0 & 0 & 0 & 0 & 0 & 0 & 1 & 0 & -1 & 0 & 0 & 1 & \overline{0} &  &  \\
 &  &  & 0 & 0 & 0 & 1 & 0 & -1 & 0 & 1 & 0 & 0 & 0 &  &  &  \\
 &  &  &  & 1 & 0 & -1 & 0 & 0 & 1 & -1 & 1 & 0 &  &  &  &  \\
 &  &  &  &  & 1 & 0 & 0 & 0 & 0 & 0 & 0 &  &  &  &  &  \\
 &  &  &  &  &  & 0 & 1 & 0 & -1 & 1 &  &  &  &  &  &  \\
 &  &  &  &  &  &  & 0 & 0 & 1 &  &  &  &  &  &  &  \\
 &  &  &  &  &  &  &  & 1 &  &  &  &  &  &  &  & 
\end{array}.
\end{equation*}

We write $\AST_n$ for the set of all ASTs of order $n$.
In the example, the underlined zeros form two all-zero columns on
the left and the overlined zeros form three on the right.
Note that each column has sum zero or one. Additionally, the central
column ends in the bottom entry $1$ and hence has sum one. Finally,
summing all entries by rows gives $n$, so exactly $n-1$ other columns
have sum one.

Robbins and Rumsey encountered ASMs in the early 1980s while studying the
$\lambda$-determinant. Their expansion, published in 1986~\cite{RobbinsRumsey},
extends the Leibniz formula from permutation matrices to all ASMs.
Mills, Robbins and Rumsey stated the following conjecture
in 1982~\cite[p.~79]{MRR82} and again in 1983~\cite{MRR}.
\begin{equation*}
 \#\ASM_n=\prod\limits_{i=0}^{n-1}\frac{\left(3i+1\right)!}{\left(n+i\right)!}.
\end{equation*}
The first proof, by Zeilberger~\cite{Zeilberger}, and Kuperberg's subsequent
six-vertex proof~\cite{Kuperberg} were both published in 1996. More generally,
Zeilberger proved the equinumerosity of $(n,k)$-Gog and $(n,k)$-Magog
trapezoids, where $k$ is the number of retained diagonals. We know
of no six-vertex proof of this extension.

The product for $\#\ASM_n$ occurs in Andrews' 1979 enumeration of descending
plane partitions with parts at most $n$~\cite{AndrewsDPP} and in his
1994 enumeration of totally symmetric self-complementary plane partitions
in a $2n\times2n\times2n$ box~\cite{AndrewsTSSCPP}.
In two 2005 preprints, Fischer derived an operator formula for monotone
triangles~\cite{FischerOperator} and used it to give a new proof of
the refined ASM theorem~\cite{FischerRefined}.

The search for natural bijections between ASMs and these two
classes of plane partitions continues. In 2019, Fischer and
Konvalinka~\cite{FischerKonvalinkaII} used signed sets and the involution
principle to construct bijections between Cartesian products which imply
the refined ASM--DPP equinumerosity. See also their 2020
account~\cite{FischerKonvalinka}.

\begingroup
\emergencystretch=1.5em
Another class of objects equinumerous to ASMs has been introduced by
Ayyer, Behrend and Fischer in their 2016 preprint, namely
the alternating sign triangles defined above. More precisely, they
proved that the number of $-1$'s and the inversion number have the
same joint distribution on ASMs and ASTs of order $n$~\cite[Theorem~5.5]{ABF}.
In her 2018 preprint, Fischer~\cite[Section~8]{FischerAST} recorded
a conjecture of Behrend refining this result by two additional
boundary statistics.\par
\endgroup

In the same paper, Fischer~\cite[Theorem~1]{FischerAST} used constant
terms to show that a statistic $\rho$ on ASTs is equidistributed with
the position of the unique $1$ in the top row of an ASM.
Her proof relates ASTs of order $n$ to $(0,n,n)$-Magog triangles,
which are in bijection with totally symmetric self-complementary
plane partitions in a $2n\times2n\times2n$ box.

In 2023, the author refined this enumeration by prescribing zero columns
at both ends of an AST. The resulting alternating sign pentagons were
shown to be equinumerous with the corresponding Magog
pentagons~\cite[Theorem~2.5]{Gangl}.

A generalisation of Zeilberger's result on Gog and Magog trapezoids
was conjectured by Krattenthaler in 1996~\cite{Krattenthaler}.
He introduced a parameter $m\ge0$ in the upper bounds on the entries.
For $m=0$ one recovers Zeilberger's trapezoids. For the case $k=n$ this
was resolved recently by Fischer and H\"ongesberg. In their 2026
preprint~\cite[Corollary~3]{FischerHoengesberg} they proved that
there are as many $(m,n,n)$-Gog triangles as $(m,n,n)$-Magog triangles
for every $m\ge0$ and $n\ge1$.
On the same day, Tri Lai published an independent preprint containing
a proof of Krattenthaler's full conjecture, including the refinement
by the numbers of minima and maxima for all $m\ge0$ and
$1\le k\le n$~\cite[Theorem~1.3]{Lai}.

Our main result is not a generalisation but a refinement of Zeilberger's
result on Gog and Magog trapezoids. It is equivalent to the specialization
of Behrend's aforementioned conjecture in which only the two boundary
statistics are retained. In a 2023 preprint, the author formulated this
refinement in terms of Gog and Magog pentagons~\cite[Conjecture~6.5]{Gangl}.

\subsection*{The main result}
For $0\le l,r\le n-1$, let $\ASM_n\left(l,r\right)$ be the set of matrices
$A=\left(a_{i,j}\right)\in\ASM_n$ with
\begin{equation*}
 a_{i,j}=0\quad\text{if }i+j\le l+1\text{ or }j-i\ge n-r .
\end{equation*}
The first inequality prescribes a zero triangle of side length $l$
at the upper left, the second one of side length $r$ at the upper right.
They prescribe $\binom{l+1}{2}$ and $\binom{r+1}{2}$ entries, respectively.
The maximal zero corners may be larger.

Define their maximal sizes by
\begin{equation*}
 \Lcut\left(A\right)=\max\left\{l:A\in\ASM_{n}\left(l,0\right)\right\},\qquad
 \Rcut\left(A\right)=\max\left\{r:A\in\ASM_{n}\left(0,r\right)\right\}.
\end{equation*}
These are the statistics $T_L\left(A\right)$ and $T_R\left(A\right)$
in Behrend's conjecture~\cite[Section~8]{FischerAST}.
For the matrix $A$ displayed above, $a_{2,2}=a_{3,8}=1$, together with the zero entries in the
specified corners, shows that
$T_L\left(A\right)=2$ and $T_R\left(A\right)=3$.

For $0\le l,r\le n-1$, let $\AST_{n}\left(l,r\right)$ consist of the ASTs
whose columns $1,\ldots,l$ and $2n-r,\ldots,2n-1$ have no nonzero entries. These are prescribed lower bounds on the left and right zero margins.

The prescribed zero entries may be erased without losing
information. The remaining positions in row $i$ are
\begin{equation*}
 \max\left(i,l+1\right)\le j\le\min\left(2n-i,2n-1-r\right).
\end{equation*}
For $0\le l,r\le n-2$, these cut triangles are the
alternating sign pentagons of \cite{Gangl}, with a different
parametrization of the right boundary. Our notation also includes
the elementary extreme cases.

Let $\Lcut\left(D\right)$ and $\Rcut\left(D\right)$ be the numbers of consecutive
identically zero columns at the left and right ends. Since the
central column contains the bottom $1$, neither number exceeds
$n-1$. Then
\begin{equation*}
 \AST_{n}\left(l,r\right)=\left\{D\in\AST_{n}:\Lcut\left(D\right)\ge l,\ \Rcut\left(D\right)\ge r\right\}.
\end{equation*}

For the triangle $D$ displayed above, columns $1,2$ and $15,16,17$
are zero, while $d_{2,3}=d_{3,14}=1$. Hence
$T_L\left(D\right)=2$ and $T_R\left(D\right)=3$ as well.

The conjecture of Behrend mentioned above asserts that $T_L$, $T_R$,
the number of $-1$'s and the inversion number have the same joint
distribution on ASMs and ASTs of order $n$. We prove the specialization
in which only $T_L$ and $T_R$ are retained. For the proof it is
convenient to count the arrays for which $T_L\ge l$ and $T_R\ge r$.

\begin{theorem}[Two-boundary specialization of Behrend's conjecture]\label{thm:main}
For $n\ge1$ and ${0\le l,r\le n-1}$,
\begin{equation*}
 \#\ASM_{n}\left(l,r\right)=\#\AST_{n}\left(l,r\right).
\end{equation*}
Both sides vanish if $l+r\ge n$.
\end{theorem}

\begin{corollary}\label{cor:two-boundary}
The maximal boundary sizes have the same joint distribution on
ASMs and ASTs of order $n$:
\begin{equation*}
 \sum\limits_{A\in\ASM_{n}}u^{\Lcut\left(A\right)}v^{\Rcut\left(A\right)}
 =\sum\limits_{D\in\AST_{n}}u^{\Lcut\left(D\right)}v^{\Rcut\left(D\right)}.
\end{equation*}
\end{corollary}

\begin{proof}[Proof of Corollary~\ref{cor:two-boundary}]
The number of matrices $A\in\ASM_n$ with $\left(T_L\left(A\right),T_R\left(A\right)\right)=\left(l,r\right)$ is
\begin{equation*}
 \#\ASM_n\left(l,r\right)-\#\ASM_n\left(l+1,r\right)-\#\ASM_n\left(l,r+1\right)+\#\ASM_n\left(l+1,r+1\right).
\end{equation*}
A count is zero if either cut size exceeds $n-1$. The same difference
counts ASTs with those exact boundary sizes. By Theorem~\ref{thm:main} the four terms agree for the
two families, so the numbers at each exact pair of sizes agree.
Conversely, summing over exact sizes at least $\left(l,r\right)$ gives the counts
in the theorem.
\end{proof}

Up to reflection and the elementary boundary cases, Theorem~\ref{thm:main}
is equivalent to the following refinement of Zeilberger's Gog--Magog theorem.

\begin{corollary}[Equinumerosity of Gog and Magog pentagons {\cite[Conjecture~6.5]{Gangl}}]
\label{cor:pentagons}
Let $0\le l\le r\le n-2$ with $l+r\le n-1$, and put $k=n-1-r$.
There are as many $(0,n,k,l+1)$-Gog pentagons as
$(0,n,k,n+k-2-l)$-Magog pentagons.
\end{corollary}

\begin{proof}[Proof of Corollary~\ref{cor:pentagons}]
Under the usual ASM--Gog correspondence~\cite[Section~6]{Gangl}, row $i$
of the Gog triangle lists in increasing order the columns $c$ for which
$\sum_{s=i}^n a_{s,c}=1$. Since the sums for $i$ and $i+1$ differ
by $a_{i,c}$, the prescribed zero corners are equivalent to
\[
 g_{i,j}=j\quad(i+j\le l+2),\qquad
 g_{i,j}=i+j-1\quad(j>k).
\]
Deleting the columns $j>k$ gives precisely the $(0,n,k,l+1)$-Gog
pentagons, since the bound $g_{i,k}\le i+k-1$ allows us to restore
the deleted columns uniquely. If $l=k$, the two prescriptions agree
at their only common entry $g_{1,k+1}=k+1$.

On the other hand, setting the right boundary equal to
$2n-3-r=n+k-2$ in \cite[Theorem~2.5]{Gangl} and summing over all
values of $\rho$, we find that $\#\AST_n(l,r)$ is the number of
$(0,n,k,n+k-2-l)$-Magog pentagons. The assertion now follows from
Theorem~\ref{thm:main}.
\end{proof}

When $l=0$, the two counts are those of $(n,k)$-Gog and $(n,k)$-Magog
trapezoids in Zeilberger's theorem~\cite[Lemma~1]{Zeilberger}.

\section{Preliminary reductions and outline of the proof}\label{sec:reductions}
Reversing the order of the columns interchanges the left and right
boundaries of an ASM as well as of an AST. In proving
Theorem~\ref{thm:main} we may therefore assume that $l\le r$.
The following lemma deals in particular with the case $k=n-r-1=0$.

\begin{lemma}\label{lem:extreme-cuts}
Let $0\le l,r\le n-1$. If $l+r\ge n$, then both $\ASM_n(l,r)$ and
$\AST_n(l,r)$ are empty. If $l+r=n-1$, there is a bijection between
$\AST_n(l,r)$ and $\ASM_n(l,r)$ which preserves the number of $-1$'s.
\end{lemma}
\begin{proof}
If $l+r\ge n$, the two prescribed zero corners of an ASM cover its
entire first row, contradicting the fact that its sum is one.
An AST would have at most $2n-1-l-r<n$ columns containing nonzero
entries, whereas exactly $n$ columns have sum one.

Suppose now that $l+r=n-1$ and let $D\in\AST_n(l,r)$. Delete the
first $l$ and the last $r$ columns of $D$. The remaining $n$ columns,
numbered $l+1,\ldots,l+n$ in $D$, must all have sum one. Complete
these columns to an $n\times n$ square by inserting zeros outside
the triangle. Since the nonzero entries in each row and column
alternate and have sum one, we obtain an ASM.

Rotate this matrix through $180^\circ$. The resulting ASM
$A=(a_{i,j})$ is given by
\[
 a_{i,j}=
 \begin{cases}
 d_{n+1-i,n+l+1-j},&n+1-i\le n+l+1-j\le n-1+i,\\
 0,&\text{otherwise}.
 \end{cases}
\]
Since $l+r=n-1$, we may rewrite the condition in the first line as
\[
 l+2-i\le j\le l+i
 \qquad\text{or, equivalently,}\qquad
 i+j\ge l+2\quad\text{and}\quad j-i\le n-r-1.
\]
Thus the zeros inserted in completing the square occupy precisely
the two prescribed corners of $A$.

Conversely, rotate $A\in\ASM_n(l,r)$ through $180^\circ$ and erase
the two triangles of prescribed zeros, now at the bottom of the square.
Adjoining $l$ zero columns on the left and $r$ on the right gives an
AST in $\AST_n(l,r)$. These operations invert the preceding construction
and preserve the number of $-1$'s.
\end{proof}

It remains to prove Theorem~\ref{thm:main} for $0\le l\le r$ and
$l+r\le n-2$. Putting $k=n-r-1$, we have
\[
 l<k,\qquad l+1\le r+1=n-k.
\]
Thus $d=k-l$ is positive. The constant term formulas also hold for
$d=0$ provided $k\ge1$, so we state them in the range
\begin{equation}\label{eq:reduced-admissible}
 0\le l\le r\le n-2,\qquad l+r\le n-1.
\end{equation}

\subsection*{Outline of the proof}
Our proof is based on the averaging argument used by Zeilberger
to prove the equinumerosity of Gog and Magog
trapezoids~\cite[Lemma~1]{Zeilberger}. To bring out this simple idea,
we adopt a somewhat unusual order of presentation. We prove
Theorem~\ref{thm:main} in Section~\ref{sec:comparison} and defer the
technical details to Sections~\ref{sec:polynomial-identities}--\ref{sec:asm-reduction}.

Proposition~\ref{prop:reduced-constant-terms} expresses both counts as
constant terms in $k$ variables. Reflecting $x_i$ in a factor common
to both denominators gives the additional factor for ASMs,
\[
 1-x_ix_j\quad\xrightarrow{\;x_i\mapsto1-x_i\;}\quad 1-(1-x_i)x_j
 \qquad (1\le i<j\le k).
\]
This suggests averaging over all permutations and independent reflections
of the variables. To this end, we first write each count as the coefficient
of $x_1^{-1}\cdots x_k^{-1}$ in a rational function. The point is that
the two rational functions have the same average and that averaging
leaves this coefficient unchanged.

On bringing the summands to a common denominator, we reduce the
equality of the two averages to two antisymmetrization identities.
In Section~\ref{sec:polynomial-identities} we prove the ASM identity and
deduce the AST identity from Zeilberger's Sublemma~1.5~\cite{Zeilberger}.

That averaging preserves the coefficient in question requires some
care, since after reflection the order of expansion may matter.
We prove this invariance in Section~\ref{sec:reflection-invariance}.
It is here that we need the inequality $l+1\le n-k$.

Finally, in Section~\ref{sec:ast-reduction} we derive the AST constant
term from the author's sum of determinants~\cite[Theorem~3.3]{Gangl} and in
Section~\ref{sec:asm-reduction} the ASM constant term from Fischer's
formula for truncated monotone triangles.

Lemma~\ref{lem:ct-complement-minors} on complementary minors is the
key to both derivations. It allows us to pass from minors of order
$n-1$ for ASTs and of order $r+1$ for ASMs to minors of order~$k$ in
both cases. We believe that this lemma is of independent interest
for weighted enumerations. The generating functions may have any
power series $F(z)$ with $F(0)\ne0$ as a common factor. Moreover,
since the identity holds for each minor separately, one may assign
a weight to each choice of columns.

\Needspace{9\baselineskip}
\section{The constant terms and the proof of the main theorem}
\label{sec:comparison}
We state the two counting formulas in
Proposition~\ref{prop:reduced-constant-terms} and deduce
Theorem~\ref{thm:main} by averaging them. The polynomial and reflection
identities needed for this deduction are proved in
Sections~\ref{sec:polynomial-identities} and~\ref{sec:reflection-invariance};
the counting formulas themselves are proved in
Sections~\ref{sec:ast-reduction} and~\ref{sec:asm-reduction}.

\subsection{The two constant terms}
Let $K$ be a field of characteristic zero. The \emph{constant term} of a
formal Laurent series $F(x)=\sum_{j\in\mathbb Z}a_jx^j\in K((x))$ is the
coefficient $a_0$ of $x^0$. Extracting this coefficient defines the
$K$-linear operator
\begin{equation*}
 \CT_x\colon K((x))\longrightarrow K,\qquad
 \CT_x[F(x)]=[x^0]F(x)=a_0.
\end{equation*}
For an iterated Laurent series in $x_1,\ldots,x_k$, we use the convention
\begin{equation*}
 \CT_{x_1,\ldots,x_k}\left[F\left(x_1,\ldots,x_k\right)\right]
 =\CT_{x_1}\left[\CT_{x_2}\left[\cdots\CT_{x_k}\left[F\left(x_1,\ldots,x_k\right)\right]\cdots\right]\right].
\end{equation*}
We first extract the constant term in $x_k$ and continue from right
to left. Rational expressions are expanded in this order, after any
indicated substitutions. If all nonmonomial denominator factors have
nonzero constant term, the order does not matter. Otherwise, different
expansion orders can give different constant terms for the same rational function.

\begin{definition}[Fibonacci polynomials]
The polynomials $\phi_m(y)$, $m\ge0$, are defined by the recurrence
\begin{equation}\label{alg:eq:F-definition}
 \phi_0\left(y\right)=0,\qquad \phi_1\left(y\right)=1,\qquad
 \phi_m\left(y\right)=\phi_{m-1}\left(y\right)-y\phi_{m-2}\left(y\right)\quad\left(m\ge2\right).
\end{equation}
\end{definition}
At $y=x\left(1-x\right)$ the characteristic polynomial of this recurrence is
$\left(X-x\right)\left(X-\left(1-x\right)\right)$. Thus the difference of the two geometric sequences
$\left(1-x\right)^m$ and $x^m$, divided by $1-2x$, satisfies the recurrence.
Its values at $m=0,1$ are $0,1$, respectively, so
\begin{equation}\label{alg:eq:Binet}
 \phi_m\left(x\left(1-x\right)\right)=\frac{\left(1-x\right)^m-x^m}{1-2x}\qquad\left(m\ge0\right).
\end{equation}
The quotient is understood as a polynomial.

\begin{definition}[Fibonacci determinant polynomial]
For integers $k,d\ge0$, set
\begin{equation}\label{eq:boundary-H}
 \Phi_{k,d}\left(y_1,\ldots,y_k\right)=
 \frac{1}{\prod\limits_{1\le i<j\le k}\left(y_j-y_i\right)}
 \det\limits_{1\le i,j\le k}\left(\begin{cases}
 y_i^{j-1}\phi_{3\left(k-j\right)+3-d}\left(y_i\right),&j\le k-d,\\
 y_i^{j-1},&j>k-d.
 \end{cases}\right).
\end{equation}
We take $\Phi_{0,d}=1$ by the empty determinant convention.
\end{definition}
The determinant is alternating, so its quotient by the Vandermonde is
a symmetric polynomial. For $0\le d\le k$, the last $d$ columns are
monomials. For $d\ge k$ all columns are monomials and the quotient is
one. In each column $j\le k-d$, the Fibonacci factor is $\phi_m(y_i)$
with subscript $m=3(k-j)+3-d\ge 2d+3$, since $k-j\ge d$.
In lists of arguments, an empty range of indices is omitted.

To relate $\Phi_{k,2}$ to $\Phi_{k,0}$, we first write $\Phi_{k,2}$
using the same Fibonacci formula in every column. This allows us to
apply the recurrence column by column in the derivation of
\eqref{alg:eq:H-full-cut} below. The uniform formula is
\begin{equation}\label{eq:omega-det}
 \Phi_{k,2}\left(y_1,\ldots,y_k\right)=
 \frac{\det\limits_{1\le i,j\le k}
       \left(y_i^{j-1}\phi_{3\left(k-j\right)+1}\left(y_i\right)\right)}
      {\prod\limits_{1\le i<j\le k}\left(y_j-y_i\right)}.
\end{equation}
To obtain \eqref{eq:omega-det} from \eqref{eq:boundary-H} for $d=2$
and $k\ge2$, subtract twice the last column from the penultimate column.
This preserves the determinant and changes the penultimate entry in row $i$ to
$y_i^{k-2}-2y_i^{k-1}=y_i^{k-2}\phi_4(y_i)$.
The last entry already equals $y_i^{k-1}\phi_1(y_i)$ since $\phi_1=1$,
and the first $k-2$ columns already have the form in \eqref{eq:omega-det}.
For $k=1$ the only entry is $\phi_1(y_1)=1$, and for $k=0$ both
formulas give one by the empty determinant convention.

We will use the following relation between $d=0$ and $d=2$,
\begin{equation*}\tag{\ref*{eq:omega-det}$'$}\label{alg:eq:H-full-cut}
 \Phi_{k,0}\left(y_1,\ldots,y_k\right)=\prod\limits_{i=1}^k\left(1-y_i\right)
 \Phi_{k,2}\left(y_1,\ldots,y_k\right).
\end{equation*}
Indeed, the recurrence \eqref{alg:eq:F-definition} gives
\begin{equation*}
 y^{j-1}\phi_{3k-3j+3}\left(y\right)+y^j\phi_{3k-3j}\left(y\right)
 =\left(1-y\right)y^{j-1}\phi_{3k-3j+1}\left(y\right),\qquad 1\le j\le k .
\end{equation*}
Add the original column $j+1$ to column $j$ for $1\le j<k$.
This column transformation has determinant one. For $j=k$ the
second term in the identity already vanishes since $\phi_0\left(y\right)=0$.
Factoring $1-y_i$ out of each row now gives \eqref{alg:eq:H-full-cut}.

\begin{definition}[Antisymmetrizers]
Let $B_k=S_k\ltimes\left(\mathbb Z/2\mathbb Z\right)^k$ act by permutations
and the reflections $x_i\mapsto1-x_i$. The \emph{antisymmetrizer} acts by
\begin{equation*}
 \ASym_{x_1,\ldots,x_k}\left[f\left(x_1,\ldots,x_k\right)\right]
 =\sum\limits_{\sigma\in S_k}\sgn\left(\sigma\right)\left(\sigma\cdot f\right)\left(x_1,\ldots,x_k\right).
\end{equation*}
Including the reflections gives the \emph{coloured antisymmetrizer}
\begin{equation}\label{eq:antisymmetrizers}
 \ASym^{B}_{x_1,\ldots,x_k}\left[f\left(x_1,\ldots,x_k\right)\right]
 =\sum\limits_{g\in B_k}\sgn\left(g\right)\left(g\cdot f\right)\left(x_1,\ldots,x_k\right).
\end{equation}
Here $\left(g\cdot f\right)\left(x_1,\ldots,x_k\right)=f\left(g\cdot x_1,\ldots,g\cdot x_k\right)$. Permutations act by $\sigma\cdot x_i=x_{\sigma\left(i\right)}$. The sign is the
permutation sign times $-1$ for each reflected variable. Both sums are unnormalized.
\end{definition}

\Needspace{8\baselineskip}
\begin{lemma}[Recurrence for the coloured antisymmetrizer]\label{lem:coloured-recurrence}
Let $k\ge1$ and let $f$ be a rational function in $k$ variables.
Write $\mathbf x=(x_1,\ldots,x_k)$ and let $\mathbf x_{\hat j}$ be
the tuple obtained by omitting $x_j$ and retaining the order of the
other variables. Then
\[
 \ASym^B_{\mathbf x}[f(\mathbf x)]
 =\sum\limits_{i=1}^k(-1)^{k-i}\,
   \ASym^B_{\mathbf x_{\hat i}}\!\left[
   f(\mathbf x_{\hat i},x_i)-f(\mathbf x_{\hat i},1-x_i)\right].
\]
On the right $x_i$ is treated as a parameter. On the empty tuple
the antisymmetrizer acts as the identity.
\end{lemma}
\begin{proof}
In \eqref{eq:antisymmetrizers} we group the summands according to
the index $i$ for which the last argument of $f$ is $x_i$ or $1-x_i$.
Moving $x_i$ to the end of $\mathbf x$ takes $k-i$ adjacent
transpositions. The two choices for the last argument have opposite
signs. Summing over all signed permutations of $\mathbf x_{\hat i}$
therefore gives the $i$th summand on the right-hand side.
\end{proof}

A polynomial invariant under
each reflection is a polynomial in $y_i=x_i\left(1-x_i\right)$: this follows by
writing it in powers of $x_i-1/2$. Permutation invariance then gives
symmetry in $y_1,\ldots,y_k$. Similarly, a polynomial changing by $\sgn\left(g\right)$ is
\begin{equation*}
 \prod\limits_{i=1}^k\left(1-2x_i\right)\prod\limits_{1\le i<j\le k}\left(y_i-y_j\right)
\end{equation*}
times a symmetric polynomial in $y_1,\ldots,y_k$. Indeed, it vanishes at
$x_i=1/2$, $x_i=x_j$ and $x_i=1-x_j$, and the quotient by these
linear factors is invariant.

For the counting formulas in this section assume \eqref{eq:reduced-admissible},
and put $k=n-r-1$ and $y_i=x_i\left(1-x_i\right)$ for $1\le i\le k$.
We will use
\begin{equation*}
 y_i-y_j=x_i\left(1-x_i\right)-x_j\left(1-x_j\right)=\left(x_i-x_j\right)\left(1-x_i-x_j\right).
\end{equation*}

The two specializations needed for counting are $d=2$, given in
\eqref{eq:omega-det}, and $d=k-l$. For the latter, \eqref{eq:boundary-H}
reads
\begin{equation*}
 \Phi_{k,k-l}\left(y_1,\ldots,y_k\right)=\frac{1}{\prod\limits_{1\le i<j\le k}\left(y_j-y_i\right)}
 \det\limits_{1\le i,j\le k}\left(\begin{cases}
 y_i^{j-1}\phi_{2k+l-3j+3}\left(y_i\right),&j\le l,\\
 y_i^{j-1},&j>l.
 \end{cases}\right).
\end{equation*}
The two counting formulas take the following form.

\Needspace{12\baselineskip}
\begin{proposition}\label{prop:reduced-constant-terms}
For $0\le l\le r\le n-2$ and $l+r\le n-1$, the following hold.
\begin{enumerate}
\item We have
\begin{equation}\label{eq:ast-weighted}
 \#\AST_n\left(l,r\right)=\CT_{x_1,\ldots,x_k}\left[
 \frac{\Phi_{k,k-l}\left(y_1,\ldots,y_k\right)\prod\limits_{i=1}^k\left(1-2x_i\right)\prod\limits_{1\le i<j\le k}\left(y_i-y_j\right)}
 {\prod\limits_{i=1}^k x_i^{n+k-i-1}\left(1-x_i\right)^{n+k+1}\prod\limits_{1\le i<j\le k}\left(1-x_ix_j\right)}
 \right].
\end{equation}
\item We have
\begin{equation}\label{eq:mt-weighted}
 \#\ASM_n\left(l,r\right)=\CT_{x_1,\ldots,x_k}\left[
 \frac{\Phi_{k,2}\left(y_1,\ldots,y_k\right)\prod\limits_{i=1}^k\left(1-2x_i\right)\prod\limits_{1\le i<j\le k}\left(y_i-y_j\right)
       \prod\limits_{i=1}^l x_{k-l+i}^i}
 {\prod\limits_{i=1}^k x_i^{n-1}\left(1-x_i\right)^{n+i+1}
  \prod\limits_{1\le i<j\le k}\left(1-x_ix_j\right)\left(1-\left(1-x_i\right)x_j\right)}\right].
\end{equation}
\end{enumerate}
\end{proposition}
The two formulas are proved in Sections~\ref{sec:ast-reduction}
and~\ref{sec:asm-reduction}, respectively.

\subsection{Comparison by averaging}
We shall use Theorem~\ref{thm:weighted-reflection} to average over $B_k$.
The factor common to the two numerators in \eqref{eq:ast-weighted}
and \eqref{eq:mt-weighted} changes sign under each reflection and each
transposition. It will thus give rise to the coloured antisymmetrizer
in both averages.

\begin{proof}[Proof of Theorem~\ref{thm:main}]
For the proof by antisymmetrization we need $k=n-r-1\ge1$ to apply
Proposition~\ref{prop:reduced-constant-terms}. Lemma~\ref{lem:extreme-cuts}
settles the case $k=0$, since then $r=n-1$. By the reduction in
Section~\ref{sec:reductions} we may assume \eqref{eq:reduced-admissible}.

Write $\mathbf x=(x_1,\ldots,x_k)$ and $\mathbf y=(y_1,\ldots,y_k)$,
where $y_i=x_i(1-x_i)$. Divide the fractions inside the constant terms
in \eqref{eq:ast-weighted} and \eqref{eq:mt-weighted} by
$\prod_{i=1}^k x_i$ and denote the resulting rational functions by
$R_{\mathrm{AST}}$ and $R_{\mathrm{ASM}}$, respectively. Then
\[
 \#\AST_n(l,r)=[x_1^{-1}\cdots x_k^{-1}]R_{\mathrm{AST}},
 \qquad
 \#\ASM_n(l,r)=[x_1^{-1}\cdots x_k^{-1}]R_{\mathrm{ASM}}.
\]
We obtain $R_{\mathrm{AST}}$ and $R_{\mathrm{ASM}}$ from
\eqref{refl:eq:J-AST} and \eqref{refl:eq:J-ASM} by taking, respectively,
\[
 P(\mathbf x)=\Phi_{k,k-l}(\mathbf y)
 \qquad\text{and}\qquad
 P(\mathbf x)=\left(\prod\limits_{i=1}^k x_i\right)
              \prod\limits_{a=1}^l x_{k-l+a}^a.
\]
In the second expression the factor $\prod_{i=1}^k x_i$ reduces
the powers $x_i^{n+1}$ in the denominator of \eqref{refl:eq:J-ASM}
to $x_i^n$. By \eqref{alg:eq:omega-zero-degree},
\[
 \deg_{x_i}\Phi_{k,k-l}(\mathbf y)
 \le 2\left\lfloor\frac{l+1}{2}\right\rfloor\le l+1.
\]
The second polynomial also has degree at most $l+1$ in each variable.
Since $l+1\le r+1=n-k$, Theorem~\ref{thm:weighted-reflection} permits us
to replace each rational function by its average over $B_k$ without
changing the indicated coefficient. It therefore suffices to show that
\[
 \sum\limits_{g\in B_k}g\cdot R_{\mathrm{AST}}
 =\sum\limits_{g\in B_k}g\cdot R_{\mathrm{ASM}}.
\]

We first find a common denominator for all the summands. Since the
exponents of $x_i$ and $1-x_i$ in either denominator are at most
$n+k+1$, the product of the corresponding powers divides $y_i^{n+k+1}$.
For $1\le i<j\le k$, let $Q_{ij}$ be the product of the four factors
obtained from $1-x_ix_j$ by reflecting $x_i$ and $x_j$ independently.
Substituting $t=x_j$ and $t=1-x_j$ in
\[
 (1-x_it)(1-(1-x_i)t)=1-t+y_it^2
\]
and multiplying the two identities, we obtain
\begin{equation}\label{eq:pair-orbit}
\begin{aligned}
 Q_{ij}
 &=(1-x_ix_j)(1-(1-x_i)x_j)(1-x_i(1-x_j))(1-(1-x_i)(1-x_j))\\
 &=(1-x_j+y_i x_j^2)\bigl(x_j+y_i(1-x_j)^2\bigr)\\
 &=y_j+y_i\bigl(x_j^3+(1-x_j)^3\bigr)+y_i^2y_j^2\\
 &=y_i+y_j-3y_iy_j+y_i^2y_j^2.
\end{aligned}
\end{equation}
Denote by $D(\mathbf y)$ a common denominator for all the summands
$g\cdot R_{\mathrm{AST}}$ and $g\cdot R_{\mathrm{ASM}}$, for~any~$g\in B_k$,
and by $\Delta(\mathbf x)$ the alternating factor in
\eqref{eq:ast-weighted} and \eqref{eq:mt-weighted}. We take
\[
 D(\mathbf y)=\prod\limits_{i=1}^k y_i^{n+k+1}
              \prod\limits_{1\le i<j\le k}Q_{ij},
 \qquad
 \Delta(\mathbf x)=\prod\limits_{i=1}^k(1-2x_i)
              \prod\limits_{1\le i<j\le k}(y_i-y_j).
\]
Since $g\cdot D=D$ and $g\cdot\Delta=\sgn(g)\Delta$ for $g\in B_k$,
we have, for either choice of $R$,
\begin{align*}
 \sum\limits_{g\in B_k}g\cdot R
 &=\frac{\Delta(\mathbf x)}{D(\mathbf y)}
   \sum\limits_{g\in B_k}\sgn(g)\,
   g\cdot\left(\frac{D(\mathbf y)}{\Delta(\mathbf x)}R\right)\\
 &=\frac{\Delta(\mathbf x)}{D(\mathbf y)}
   \ASym^B_{\mathbf x}\!\left[\frac{D(\mathbf y)}{\Delta(\mathbf x)}R\right].
\end{align*}

We now compute the two polynomials inside the coloured antisymmetrizers.
For $1\le i\le k$ the powers of $x_i$ and $1-x_i$ give, respectively,
\[
 \frac{y_i^{n+k+1}}{x_i^{n+k-i}(1-x_i)^{n+k+1}}=x_i^{i+1},
 \qquad
 \frac{y_i^{n+k+1}}{x_i^n(1-x_i)^{n+i+1}}
 =x_i^{k+1}(1-x_i)^{k-i}.
\]
For $1\le i<j\le k$ we have, by \eqref{eq:pair-orbit},
\begin{align*}
 \frac{Q_{ij}}{1-x_ix_j}
 &=(1-(1-x_i)x_j)\bigl(x_j+y_i(1-x_j)^2\bigr),\\
 \frac{Q_{ij}}{(1-x_ix_j)(1-(1-x_i)x_j)}
 &=x_j+y_i(1-x_j)^2.
\end{align*}
Consequently,
\begin{align*}
 \frac{D(\mathbf y)}{\Delta(\mathbf x)}R_{\mathrm{AST}}
 &=\Phi_{k,k-l}(\mathbf y)\prod\limits_{i=1}^k x_i^{i+1}
   \prod\limits_{1\le i<j\le k}
 (1-(1-x_i)x_j)\bigl(x_j+y_i(1-x_j)^2\bigr),\\
 \frac{D(\mathbf y)}{\Delta(\mathbf x)}R_{\mathrm{ASM}}
 &=\Phi_{k,2}(\mathbf y)\prod\limits_{i=1}^k x_i^{k+1}(1-x_i)^{k-i}
   \prod\limits_{a=1}^l x_{k-l+a}^a
   \prod\limits_{1\le i<j\le k}\bigl(x_j+y_i(1-x_j)^2\bigr).
\end{align*}
Since the Fibonacci determinant polynomials are symmetric in
$y_1,\ldots,y_k$, we may take them outside the coloured antisymmetrizers.
In the first product we use
\[
 x_j+y_i(1-x_j)^2=(1-x_i(1-x_j))(1-(1-x_i)(1-x_j))
\]
to recover the three factors for each pair in Proposition~\ref{prop:square-identity}.
In the second product the choice $d=k-l$ in Theorem~\ref{thm:weyl}
gives $\prod_{a=1}^{k-d}x_{d+a}^a=\prod_{a=1}^l x_{k-l+a}^a$.
The two antisymmetrization identities therefore give
\begin{align*}
 \ASym^B_{\mathbf x}\!\left[\frac{D(\mathbf y)}{\Delta(\mathbf x)}
       R_{\mathrm{AST}}\right]
 &=(-1)^k\Delta(\mathbf x)\Phi_{k,k-l}(\mathbf y)\Phi_{k,2}(\mathbf y)^2\\
 &=\ASym^B_{\mathbf x}\!\left[\frac{D(\mathbf y)}{\Delta(\mathbf x)}
       R_{\mathrm{ASM}}\right].
\end{align*}
Thus the two averages agree. Comparing the coefficients of
$x_1^{-1}\cdots x_k^{-1}$, we obtain $\#\AST_n(l,r)=\#\ASM_n(l,r)$,
as desired.
\end{proof}
\section{Polynomial identities for the comparison}\label{sec:polynomial-identities}
The comparison in Section~\ref{sec:comparison} requires two
antisymmetrization identities. The ASM average involves a product of
two Fibonacci determinant polynomials, and the AST average involves
the square of $\Phi_{k,2}$. We first show how to remove two arguments
of $\Phi_{k,2}$ when the pair polynomial in \eqref{eq:pair-orbit}
vanishes. We use this specialization to obtain a Laplace expansion
in the proof of Theorem~\ref{thm:weyl} and to identify
Zeilberger's polynomial in Proposition~\ref{prop:square-identity}.
Throughout this section, $k$ is any nonnegative integer.
Whenever $x_i$ and $y_i$ occur together, we use $y_i=x_i(1-x_i)$.

\subsection{A determinant form and a two-variable specialization}
In the proof of Theorem~\ref{thm:weyl} we shall expand
$\Phi_{k+1,2}(y_1,\ldots,y_k,t)$ in powers of $t$. We first
determine its constant term and bound its degree. We then give
the two-variable specialization needed to apply the recurrence
of Lemma~\ref{lem:coloured-recurrence}.

First set one argument to zero. The first row
of the determinant in \eqref{eq:boundary-H} at $y_1=0$ is
$\left(1,0,\ldots,0\right)$. Expand along it and take one $y_i$ from
each remaining row. These factors cancel the factors $y_i-0$ in the
Vandermonde. Renumbering the columns gives
\begin{equation}\label{eq:phi-zero}
 \Phi_{k,d}\left(0,y_2,\ldots,y_k\right)=\Phi_{k-1,d}\left(y_2,\ldots,y_k\right)
 \qquad\left(k\ge1,\ d\ge0\right).
\end{equation}
To bound the degree in $y_i$, first consider a Fibonacci column $j\le k-d$.
By the recurrence for $\phi_m\left(y\right)$ its entry has degree at most
\begin{equation*}
 j-1+\left\lfloor\frac{3\left(k-j\right)+2-d}{2}\right\rfloor
 =\left\lfloor\frac{3k-j-d}{2}\right\rfloor
 \le\left\lfloor\frac{3k-1-d}{2}\right\rfloor.
\end{equation*}
A monomial column has degree at most $k-1$. Subtracting the degree
$k-1$ of the Vandermonde in $y_i$ therefore gives
\begin{equation}\label{alg:eq:omega-zero-degree}
 \deg_{y_i}\Phi_{k,d}\left(y_1,\ldots,y_k\right)
 \le\left\lfloor\frac{k+1-d}{2}\right\rfloor
 \qquad\left(0\le d\le k\right).
\end{equation}
For $d>k$ the polynomial is one. In particular the bound for $d=2$ is
$\left\lfloor\left(k-1\right)/2\right\rfloor$ also at $k=1$.
For the first four sizes we have
\begin{equation*}
 \Phi_{0,2}=\Phi_{1,2}\left(y_1\right)=\Phi_{2,2}\left(y_1,y_2\right)=1,\qquad
 \Phi_{3,2}\left(y_1,y_2,y_3\right)=1-y_1y_2y_3.
\end{equation*}

In the variables $u,v$, the pair polynomial from \eqref{eq:pair-orbit} is
\begin{equation*}
 Q(u,v)=u+v-3uv+u^2v^2.
\end{equation*}
Thus $Q_{ij}=Q(y_i,y_j)$. To study its zeros, introduce the rational function
\begin{equation*}
 \lambda(y)=\frac{(1-y)^3}{y^2}.
\end{equation*}
Its values at $u$ and $v$ satisfy
\begin{equation}\label{eq:lambda-difference}
 \lambda(v)-\lambda(u)
 =\frac{(u-v)Q(u,v)}{u^2v^2}.
\end{equation}
For distinct nonzero arguments, the pair polynomial vanishes precisely
when the two values of $\lambda$ agree. We first express the determinant
in powers of $\lambda$ to obtain the two-variable specialization.

\begin{lemma}\label{lem:paired-columns}
For $k=2h\ge2$,
\begin{equation}\label{eq:paired-determinant}
 \prod\limits_{1\le i<j\le k}(y_j-y_i)\Phi_{k,2}(y_1,\ldots,y_k)
 =\det\limits_{\substack{1\le i\le k\\0\le a<h}}
 \left[y_i^{k-2}\lambda(y_i)^a,\;
             y_i^{k-1}\lambda(y_i)^a\right].
\end{equation}
For each $a=0,\ldots,h-1$, the two indicated columns occur together,
in that order.
Their entries are polynomials, since
$y^{k-2}\lambda(y)^a=y^{k-2-2a}(1-y)^{3a}$.
\end{lemma}

\begin{proof}
For $k=2$, both sides of \eqref{eq:paired-determinant} are $y_2-y_1$.
Let $k\ge4$, and first take nonzero arguments.
The two entries in row $i$ of each column pair in
\eqref{eq:paired-determinant} have the common factor $y_i^{k-2}$.
Dividing row $i$ by this factor leaves the pair
$\lambda(y_i)^a,\,y_i\lambda(y_i)^a$. To compare the columns of
\eqref{eq:omega-det} with these simpler pairs, make the same division
there and reverse the column order. Numbering the reversed columns from
$j=0$, the entry in row $i$ is now
\[
 \frac{y_i^{k-1-j}\phi_{3j+1}(y_i)}{y_i^{k-2}}
 =y_i^{1-j}\phi_{3j+1}(y_i),
\]
whose formula is independent of $k$.

To express these columns in powers of $\lambda$, we use the
step of three in the Fibonacci index. For $y=x(1-x)$, the relation
$x^2=x-y$ gives $x^3+y=x(1-y)$ and its reflection.
Cube these identities, multiply them by $x^{3j-8}$ and
$(1-x)^{3j-8}$, respectively, and subtract the first from the second.
Division by $1-2x$ and the Binet formula~\eqref{alg:eq:Binet} give, for $j\ge3$,
\begin{multline*}
 \phi_{3j+1}(y)+3y\phi_{3j-2}(y)
 +3y^2\phi_{3j-5}(y)+y^3\phi_{3j-8}(y)\\
 =(1-y)^3\phi_{3j-5}(y).
\end{multline*}

For $j=2$, direct use of the Fibonacci recurrence gives
\begin{equation*}
 \phi_7(y)+2y\phi_4(y)+y^2\phi_1(y)=(1-y)^3.
\end{equation*}
The first three normalized column entries are therefore
\begin{equation*}
 y,\qquad 1-2y,\qquad (\lambda(y)+3)y-2.
\end{equation*}

The recurrence expresses each normalized column entry as a polynomial
in $\lambda(y)$. The coefficient of each power of $\lambda(y)$ has the
form $A+By$ for some $A,B\in\mathbb Q$. Modulo rational
linear combinations of $\lambda(y)^b,y\lambda(y)^b$ for $0\le b<a$,
the entries of columns $2a,2a+1$ are
\begin{equation*}
 y\lambda(y)^a,\qquad
 \bigl(1-(3a+2)y\bigr)\lambda(y)^a.
\end{equation*}
Indeed, multiplication of the recurrence by $y^{1-j}$ expresses
column $j$ as minus three times column $j-1$, plus
$(\lambda(y)-3)$ times column $j-2$, minus column $j-3$.
For $j=2a\ge4$, only the second term contributes to $\lambda(y)^a$,
with coefficient $y$. For $j=2a+1\ge3$, the coefficient of $\lambda(y)^a$ is
$-3y+1-(3a-1)y=1-(3a+2)y$.
The explicit third column starts this induction at $a=1$.

Thus each column pair has coefficient matrix
$\left(\begin{smallmatrix}0&1\\1&-(3a+2)\end{smallmatrix}\right)$
relative to $\lambda(y)^a,y\lambda(y)^a$, with determinant $-1$.
The full change of columns contributes $(-1)^h$.
It cancels the reversal sign $(-1)^{\binom k2}=(-1)^h$.
Since we divided row $i$ by $y_i^{k-2}$ before comparing the columns,
the determinant of the simpler pairs is
\begin{equation*}
 \det\limits_{\substack{1\le i\le k\\0\le a<h}}\left[\lambda(y_i)^a,\;y_i\lambda(y_i)^a\right]
 =\frac{\prod\limits_{1\le i<j\le k}(y_j-y_i)\,
              \Phi_{k,2}(y_1,\ldots,y_k)}
             {\prod\limits_{i=1}^{k}y_i^{k-2}}.
\end{equation*}
To undo the division, multiply row $i$ by $y_i^{k-2}$ for each $i$.
This cancels the denominator on the right. On the left, the entries
in row $i$ of column pair $a$ become $y_i^{k-2}\lambda(y_i)^a$
and $y_i^{k-1}\lambda(y_i)^a$, as claimed in \eqref{eq:paired-determinant}.
Both sides are polynomials, so the equality also holds at zero arguments.
\end{proof}

\begin{lemma}\label{lem:omega-specialization}
If $k\ge2$ and $y_1+y_2-3y_1y_2+y_1^2y_2^2=0$, then
\begin{equation}\label{alg:eq:omega-pair}
 \Phi_{k,2}\left(y_1,\ldots,y_k\right)
 =\prod\limits_{i=3}^k\left(1-y_1y_2y_i\right)\,
 \Phi_{k-2,2}\left(y_3,\ldots,y_k\right).
\end{equation}
\end{lemma}
\begin{proof}
The case $k=2$ follows from $\Phi_{2,2}=1$.

First suppose $k\ge4$ is even and the arguments are distinct and nonzero.
The hypothesis gives $\lambda(y_1)=\lambda(y_2)$ by
\eqref{eq:lambda-difference}.
In \eqref{eq:paired-determinant}, subtract $\lambda(y_1)$ times
each preceding column pair from the next, working right to left.
The first two rows then vanish outside the first pair.
The determinant of that pair in the first two rows is
$(y_1y_2)^{k-2}(y_2-y_1)$.

The cubic $(1-y)^3-\lambda(y_1)y^2$ has roots $y_1,y_2$,
constant term one, and leading coefficient $-1$.
In every remaining row, factor out
\begin{equation*}
 y_i^2\bigl(\lambda(y_i)-\lambda(y_1)\bigr)
 =\frac{(y_i-y_1)(y_i-y_2)(1-y_1y_2y_i)}{y_1y_2}.
\end{equation*}

The remaining determinant is the right side of
\eqref{eq:paired-determinant} at size $k-2$.
Indeed, the entries left in pair $a\ge1$ are
$y_i^{k-4}\lambda(y_i)^{a-1}$ and
$y_i^{k-3}\lambda(y_i)^{a-1}$.
Expansion in the first two rows therefore gives
\begin{multline*}
 \prod\limits_{1\le i<j\le k}(y_j-y_i)\Phi_{k,2}(y_1,\ldots,y_k)
 =(y_1y_2)^{k-2}(y_2-y_1)
 \prod_{i=3}^k\frac{(y_i-y_1)(y_i-y_2)(1-y_1y_2y_i)}{y_1y_2}\\
 {}\times\prod_{3\le i<j\le k}(y_j-y_i)
 \Phi_{k-2,2}(y_3,\ldots,y_k).
\end{multline*}
Dividing by the Vandermonde proves the claimed specialization.

The only denominators used are variables and differences of variables.
None has a common factor with $y_1+y_2-3y_1y_2+y_1^2y_2^2$.
After clearing these denominators, the difference of the two sides
of \eqref{alg:eq:omega-pair} is therefore divisible by this polynomial.
This proves the specialization also for zero or coinciding arguments.

For odd $k$, append zero, use the even case at size $k+1$, and
remove that zero from both determinant quotients by \eqref{eq:phi-zero}.
\end{proof}

\Needspace{10\baselineskip}
\subsection{The product and square antisymmetrizations}

We compare the antisymmetrization with the product of two Fibonacci
determinant polynomials by separating the last variable. The pair factors
are written using
\begin{equation*}
 \left(1-x_i\left(1-x_j\right)\right)\left(1-\left(1-x_i\right)\left(1-x_j\right)\right)=x_j+y_i\left(1-x_j\right)^2.
\end{equation*}

\begin{theorem}[Antisymmetrization identity]\label{thm:weyl}
For $k\ge0$ and $0\le d\le k$,
\begin{multline}\label{alg:eq:generalized-Weyl}
 \ASym^{B}_{x_1,\ldots,x_k}\left[
 \prod\limits_{i=1}^k x_i^{k+1}\left(1-x_i\right)^{k-i}
 \prod\limits_{i=1}^{k-d}x_{d+i}^{i}
 \prod\limits_{1\le i<j\le k}\left(x_j+y_i\left(1-x_j\right)^2\right)\right]\\
 =\left(-1\right)^k\prod\limits_{i=1}^k\left(1-2x_i\right)\prod\limits_{1\le i<j\le k}\left(y_i-y_j\right)
 \Phi_{k,2}\left(y_1,\ldots,y_k\right)\Phi_{k,d}\left(y_1,\ldots,y_k\right).
\end{multline}
\end{theorem}
\begin{proof}
We shall write the recurrence of Lemma~\ref{lem:coloured-recurrence}
as a Laplace expansion along the last column of a determinant.
Write $\mathbf x=(x_1,\ldots,x_k)$, $\mathbf y=(y_1,\ldots,y_k)$
and denote the polynomial inside the coloured antisymmetrizer in
\eqref{alg:eq:generalized-Weyl} by $P_{k,d}(\mathbf x)$.

For fixed $d\ge0$ put $m_j=\max\{1,3j-d\}$ and let
$C^{(k)}(\mathbf x)$ be the matrix with entries
\[
 C^{(k)}_{i,j}=y_i^{k-j}\bigl(x_i^{m_j}-(1-x_i)^{m_j}\bigr),
 \qquad 1\le i,j\le k.
\]
This choice of $m_j$ has the following advantage.
In the induction step we shall evaluate
$z^{3k-d}\Phi_{k+1,2}(\mathbf y,-y_i/z^3)$ at $z=x_i$ and $z=1-x_i$.
Since $d\le k\le 2(k-r)$ for $0\le r\le\lfloor k/2\rfloor$, we have
$m_{k-r}=3(k-r)-d$. Thus, on taking the difference, the term of
degree $r$ in the last argument of $\Phi_{k+1,2}$ gives rise to a
determinant with column $k-r$ in place of the last column. For $r>0$
two columns coincide, so the determinant vanishes.

We claim that
\begin{equation}\label{eq:product-determinant}
 \det C^{(k)}(\mathbf x)
 =\prod\limits_{i=1}^k(2x_i-1)
  \prod\limits_{1\le i<j\le k}(y_i-y_j)\,\Phi_{k,d}(\mathbf y).
\end{equation}
Indeed, reversing the columns in \eqref{eq:boundary-H} multiplies
the determinant by $(-1)^{\binom{k}{2}}$. Thus
\[
 \prod\limits_{1\le i<j\le k}(y_i-y_j)\,\Phi_{k,d}(\mathbf y)
 =\det\limits_{1\le i,j\le k}\left(
 \begin{cases}
  y_i^{k-j},&j\le d,\\
  y_i^{k-j}\phi_{3j-d}(y_i),&j>d.
 \end{cases}\right).
\]
For $j\le d$ we have $1\le m_j\le 2j$. By
\eqref{alg:eq:F-definition}, $\phi_{m_j}(0)=1$ and
$\deg\phi_{m_j}\le j-1$. Thus, for suitable coefficients $b_s$,
\[
 y^{k-j}\phi_{m_j}(y)
 =y^{k-j}+\sum\limits_{s=1}^{j-1}b_s y^{k-j+s}.
\]
Starting with $j=\min(d,k)$ and proceeding down to $j=1$, we add
$b_s$ times column $j-s$ to column $j$ for $1\le s<j$.
The entry in row $i$ and column $j$ is now
$y_i^{k-j}\phi_{m_j}(y_i)$ for all $i,j$. Multiplying row $i$
by $2x_i-1$ and using the Binet formula \eqref{alg:eq:Binet}
proves \eqref{eq:product-determinant}.

It remains to show that
\begin{equation}\label{eq:product-substitution}
 \ASym^B_{\mathbf x}[P_{k,d}(\mathbf x)]
 =\Phi_{k,2}(\mathbf y)\det C^{(k)}(\mathbf x).
\end{equation}
We proceed by induction on $k$, the assertion being immediate for
$k=0$. We may allow $d>k$ in \eqref{eq:product-substitution}, since
then $P_{k,d}=P_{k,k}$ and $\Phi_{k,d}=\Phi_{k,k}=1$, so that
\eqref{eq:product-determinant} gives the same determinant as for $d=k$.
In particular, we may keep $d$ fixed when passing from $k$ to $k-1$
even if $d=k$.

\Needspace{7\baselineskip}
Let $k\ge1$ and $0\le d\le k$. As in
Lemma~\ref{lem:coloured-recurrence}, $\mathbf x_{\hat j}$ and
$\mathbf y_{\hat j}$ denote the tuples obtained by omitting $x_j$
and $y_j$, respectively. Let $M_i$ be the minor obtained by deleting
row $i$ and the last column of $C^{(k)}(\mathbf x)$. Since $m_j$ is
independent of $k$, taking a factor $y_a$ out of each remaining
row $a$ gives
\[
 M_i=\det\limits_{\substack{1\le a\le k,\ a\ne i\\1\le j<k}}
       \bigl(C^{(k)}_{a,j}\bigr)
 =\left(\prod\limits_{\substack{1\le a\le k\\a\ne i}}y_a\right)
   \det C^{(k-1)}(\mathbf x_{\hat i}).
\]

The same factors occur when we separate the last argument of
$P_{k,d}$. Indeed,
\begin{align*}
 x_j^{k+1}(1-x_j)^{k-j}
 &=y_j x_j^k(1-x_j)^{k-1-j}\qquad(1\le j<k),\\
 x_k^{k+1}\prod\limits_{j=d+1}^k x_j^{j-d}
 &=x_k^{2k+1-d}\prod\limits_{j=d+1}^{k-1}x_j^{j-d}.
\end{align*}
Separating also the pairs $(j,k)$, we obtain, for $z=x_i$ or
$z=1-x_i$,
\[
 P_{k,d}(\mathbf x_{\hat i},z)
 =P_{k-1,d}(\mathbf x_{\hat i})\,z^{2k+1-d}
  \prod\limits_{\substack{1\le j\le k\\j\ne i}}
  y_j\bigl(z+y_j(1-z)^2\bigr).
\]
Each signed permutation of $\mathbf x_{\hat i}$ leaves $z$ fixed
and merely permutes the factors in the product. We may therefore
take $z^{2k+1-d}$ and the product outside the coloured antisymmetrizer.
By the induction hypothesis and the formula for $M_i$ we obtain
\[
 \ASym^B_{\mathbf x_{\hat i}}[P_{k,d}(\mathbf x_{\hat i},z)]
 =M_i z^{2k+1-d}\Phi_{k-1,2}(\mathbf y_{\hat i})
  \prod\limits_{\substack{1\le j\le k\\j\ne i}}
       \bigl(z+y_j(1-z)^2\bigr).
\]

To apply Lemma~\ref{lem:omega-specialization}, put $t=-y_i/z^3$.
Since $y_i=z(1-z)$, we have
\begin{align*}
 Q(y_i,t)&=(1-z+z^2t)\bigl(z+(1-z)^2t\bigr)=0,\\
 z+y_j(1-z)^2&=z(1-y_it y_j).
\end{align*}
Taking $y_i$ and $t$ as the two distinguished arguments in
\eqref{alg:eq:omega-pair} gives
\[
 \Phi_{k-1,2}(\mathbf y_{\hat i})
 \prod\limits_{\substack{1\le j\le k\\j\ne i}}
       \bigl(z+y_j(1-z)^2\bigr)
 =z^{k-1}\Phi_{k+1,2}(\mathbf y,t).
\]
Consequently,
\begin{equation}\label{eq:product-pair}
 \ASym^B_{\mathbf x_{\hat i}}[P_{k,d}(\mathbf x_{\hat i},z)]
 =M_i z^{3k-d}\Phi_{k+1,2}\left(\mathbf y,-\frac{y_i}{z^3}\right).
\end{equation}

By \eqref{alg:eq:omega-zero-degree} we may write
\[
 \Phi_{k+1,2}(\mathbf y,t)
 =\sum\limits_{r=0}^{\lfloor k/2\rfloor}a_r(\mathbf y)t^r.
\]
Substitution in \eqref{eq:product-pair} gives
\[
 \ASym^B_{\mathbf x_{\hat i}}[P_{k,d}(\mathbf x_{\hat i},z)]
 =M_i\sum\limits_{r=0}^{\lfloor k/2\rfloor}
       (-1)^r a_r(\mathbf y)y_i^r z^{3(k-r)-d}.
\]
For $0\le r\le\lfloor k/2\rfloor$ we have $d\le k\le 2(k-r)$,
whence $3(k-r)-d\ge k-r\ge1$. Thus $m_{k-r}=3(k-r)-d$.
The reflection $x_i\mapsto1-x_i$ leaves $M_i$ and $\mathbf y$
unchanged. In taking the difference of the two evaluations we
therefore need only consider the factor $y_i^rz^{3(k-r)-d}$. We have
\[
 y_i^r\bigl(x_i^{3(k-r)-d}-(1-x_i)^{3(k-r)-d}\bigr)
 =C^{(k)}_{i,k-r}.
\]
Hence Lemma~\ref{lem:coloured-recurrence} yields
\begin{align*}
 \ASym^B_{\mathbf x}[P_{k,d}(\mathbf x)]
 &=\sum\limits_{i=1}^k(-1)^{k-i}
   \ASym^B_{\mathbf x_{\hat i}}\!\left[
   P_{k,d}(\mathbf x_{\hat i},x_i)
   -P_{k,d}(\mathbf x_{\hat i},1-x_i)\right]\\
 &=\sum\limits_{r=0}^{\lfloor k/2\rfloor}(-1)^ra_r(\mathbf y)
   \sum\limits_{i=1}^k(-1)^{k-i} C^{(k)}_{i,k-r}M_i.
\end{align*}
Since $(-1)^{k-i}=(-1)^{i+k}$, expansion along the last column gives
\[
 \sum\limits_{i=1}^k(-1)^{k-i} C^{(k)}_{i,k-r}M_i
 =\det\limits_{1\le i\le k}
 \left[C^{(k)}_{i,1},\ldots,C^{(k)}_{i,k-1},C^{(k)}_{i,k-r}\right].
\]
For $r>0$ this determinant vanishes, since its last column repeats
column $k-r$. For $r=0$ it equals $\det C^{(k)}(\mathbf x)$. Hence
\begin{align*}
 \ASym^B_{\mathbf x}[P_{k,d}(\mathbf x)]
 &=a_0(\mathbf y)\det C^{(k)}(\mathbf x)\\
 &=\Phi_{k+1,2}(\mathbf y,0)\det C^{(k)}(\mathbf x)\\
 &=\Phi_{k,2}(\mathbf y)\det C^{(k)}(\mathbf x),
\end{align*}
where we used \eqref{eq:phi-zero} in the last step.
This proves \eqref{eq:product-substitution} and completes the induction.
\end{proof}

\Needspace{10\baselineskip}
For the AST average we use the following form of Zeilberger's
antisymmetrization identity.

\begin{proposition}[Zeilberger {\cite[Sublemma~1.5]{Zeilberger}}]
\label{prop:square-identity}
For every $k\ge0$,
\begin{multline*}
 \ASym^{B}_{x_1,\ldots,x_k}\left[\prod\limits_{i=1}^k x_i^{i+1}
 \prod\limits_{1\le i<j\le k}\left(1-\left(1-x_i\right)x_j\right)\left(1-x_i\left(1-x_j\right)\right)
                         \left(1-\left(1-x_i\right)\left(1-x_j\right)\right)\right]
 \\
 =\left(-1\right)^k\prod\limits_{i=1}^k\left(1-2x_i\right)\prod\limits_{1\le i<j\le k}\left(y_i-y_j\right)\Phi_{k,2}\left(y_1,\ldots,y_k\right)^2.
\end{multline*}
\end{proposition}
\begin{proof}
Write $\Omega_k=\Phi_k/\Delta_k$ as in
\cite[Subsublemma~1.5.2]{Zeilberger}. We divide Zeilberger's identity
$(\mathrm{Gog}=\mathrm{Magog})$ by $\Delta_k(\mathbf{x})$ and use
$(x_j-x_i)(x_j+x_i-1)=y_i-y_j$. The left-hand side of the proposition
is therefore
\[
 (-1)^k\frac{\Phi_k(\mathbf{x})^2}{\Delta_k(\mathbf{x})}
 =(-1)^k\prod\limits_{i=1}^k(1-2x_i)
 \prod\limits_{1\le i<j\le k}(y_i-y_j)\,\Omega_k(\mathbf{x})^2.
\]
It remains to show that
\[
 \Omega_k(\mathbf{x})=\Phi_{k,2}(\mathbf{y}).
\]

We proceed by induction on $k$. For $k=0,1$ both sides are one.
Let $k\ge2$. By \cite[proof of Sublemma~1.5]{Zeilberger},
$\Omega_k(\mathbf{x})$ is a polynomial in $y_1,\ldots,y_k$ of degree
at most $k-1$ in $y_1$. By \eqref{alg:eq:omega-zero-degree},
$\Phi_{k,2}(\mathbf{y})$ has degree at most $\lfloor(k-1)/2\rfloor$
in $y_1$. We compare the two polynomials at $k$ values of $y_1$.

For $x_1=0$, we obtain from \cite[(1.5.2c)]{Zeilberger}, the induction
hypothesis and \eqref{eq:phi-zero} that
\[
 \Omega_k(0,x_2,\ldots,x_k)
 =\Omega_{k-1}(x_2,\ldots,x_k)
 =\Phi_{k-1,2}(y_2,\ldots,y_k)
 =\Phi_{k,2}(0,y_2,\ldots,y_k).
\]

Now fix $2\le i\le k$ and set $x_1=1/x_i$. Then
$y_1=(x_i-1)/x_i^2$ and $Q(y_1,y_i)=0$, since the factor
$1-x_1x_i$ in \eqref{eq:pair-orbit} vanishes. For $2\le j\le k$,
$j\ne i$, we have
\[
 \frac{(1-(1-x_i)x_j)(1-(1-x_i)(1-x_j))}{x_i}
 =\frac{x_i+(1-x_i)^2y_j}{x_i}
 =1-y_1y_iy_j.
\]
We now apply \cite[(1.5.2a)]{Zeilberger}, the induction hypothesis and
Lemma~\ref{lem:omega-specialization} in turn. By symmetry we may use the
lemma with $y_1$ and $y_i$ as the first two arguments. We obtain
\begin{align*}
 \Omega_k(1/x_i,x_2,\ldots,x_k)
 &=\prod\limits_{\substack{2\le j\le k\\j\ne i}}(1-y_1y_iy_j)\,
   \Omega_{k-2}(x_2,\ldots,\widehat{x_i},\ldots,x_k)\\
 &=\prod\limits_{\substack{2\le j\le k\\j\ne i}}(1-y_1y_iy_j)\,
   \Phi_{k-2,2}(y_2,\ldots,\widehat{y_i},\ldots,y_k)
 =\Phi_{k,2}(y_1,\ldots,y_k).
\end{align*}
The $k$ values
\[
 0,\quad \frac{x_2-1}{x_2^2},\quad\ldots,\quad\frac{x_k-1}{x_k^2}
\]
are distinct in $\Q(x_2,\ldots,x_k)$. The assertion follows by
polynomial interpolation.
\end{proof}

\Needspace{22\baselineskip}
\section{Reflection invariance of the constant terms}
\label{sec:reflection-invariance}
For each of the two counts we must show that reflecting $x_j$
preserves the coefficient of $x_1^{-1}\cdots x_k^{-1}$.
We will test this on the partial fractions in $x_j$.

\begin{theorem}[Reflection identity for constant terms]
\label{thm:weighted-reflection}
Let $n\ge k\ge0$ be integers and put $y_i=x_i\left(1-x_i\right)$.
Let $P\left(x_1,\ldots,x_k\right)$ be a polynomial over $\Q$ of degree
at most $n-k$ in each variable. Let $R\left(x_1,\ldots,x_k\right)$ be
either of the two rational expressions
\begin{equation}\label{refl:eq:J-AST}
 \frac{P\left(x_1,\ldots,x_k\right)\prod\limits_{i=1}^k\left(1-2x_i\right)\prod\limits_{1\le i<j\le k}\left(y_i-y_j\right)}
 {\prod\limits_{i=1}^k x_i^{n+k-i}\left(1-x_i\right)^{n+k+1}\prod\limits_{1\le i<j\le k}\left(1-x_ix_j\right)}
\end{equation}
and
\begin{equation}\label{refl:eq:J-ASM}
 \frac{P\left(x_1,\ldots,x_k\right)\prod\limits_{i=1}^k\left(1-2x_i\right)\prod\limits_{1\le i<j\le k}\left(y_i-y_j\right)\Phi_{k,2}\left(y_1,\ldots,y_k\right)}
 {\prod\limits_{i=1}^k x_i^{n+1}\left(1-x_i\right)^{n+i+1}
 \prod\limits_{1\le i<j\le k}\left(1-x_ix_j\right)\left(1-\left(1-x_i\right)x_j\right)}.
\end{equation}
Then, for every $g\in B_k$,
\begin{equation*}
 \left[x_1^{-1}\cdots x_k^{-1}\right]\left(g\cdot R\right)\left(x_1,\ldots,x_k\right)
 =\left[x_1^{-1}\cdots x_k^{-1}\right]R\left(x_1,\ldots,x_k\right).
\end{equation*}
This coefficient has the same value in every order of expansion.
\end{theorem}

\subsection{A criterion for reflection}
If we replace both $x_i$ and $x_j$ by $1-x_i$ and $1-x_j$,
respectively, the factor $1-x_ix_j$ becomes $x_i+x_j-x_ix_j$.
The expansion of its reciprocal depends on which of the two variables
we expand in first. We shall see that the partial fractions giving
rise to this difficulty do not contribute to the coefficient in
Theorem~\ref{thm:weighted-reflection}.

\Needspace{12\baselineskip}
\begin{lemma}[Reflection criterion]\label{lem:reflection-criterion}
Let $k\ge1$ and let $R(x_1,\ldots,x_k)$ be a rational function over
$\Q$ whose denominator is a product of powers of $x_i$ and $1-x_i$,
$1\le i\le k$, and distinct factors
\[
 1-ux_j,\qquad 1\le i<j\le k,\qquad u=x_i\ \text{or}\ u=1-x_i.
\]
Suppose that the following two conditions hold.
\begin{enumerate}
\item In each variable the degree of the denominator exceeds that
of the numerator by at least two.
\item For each factor $1-ux_j$ as above we have
\begin{equation}\label{refl:eq:pole-powers}
 C(u):=-\frac1u\left.\bigl((1-ux_j)R(x_1,\ldots,x_k)\bigr)\right|_{x_j=1/u}
 =\frac{N(u)}{(1-u)^m},
 \qquad \deg N\le m-2,
\end{equation}
where $m\ge2$ and $N(u)$ is a polynomial in $u$ whose coefficients
are rational functions of the variables other than $x_i$ and $x_j$.
\end{enumerate}
Then $[x_1^{-1}\cdots x_k^{-1}]R(x_1,\ldots,x_k)$ is unchanged by
permutations and reflections of the variables and is independent of
the order of expansion.
\end{lemma}

\begin{proof}
Fix an order of expansion and write $X=x_\ell$, where $1\le\ell\le k$.
By \textup{(i)}, the partial fraction decomposition of $R$ with
respect to $X$ is of the form
\[
 R=\sum_{p=1}^r\frac{A_p}{X^p}
   +\sum_{p=1}^s\frac{B_p}{(1-X)^p}
   +\sum_\alpha\frac{C_\alpha}{X-\alpha},
\]
where $\alpha$ runs through the poles other than $0$ and $1$.
We take missing coefficients to be zero. On substituting $X=1/v$
and comparing coefficients of $v$, we obtain, again by \textup{(i)},
\[
 0=A_1-B_1+\sum_\alpha C_\alpha.
\]
Eliminating $A_1$ gives
\begin{equation}\label{refl:eq:partial-fractions}
 R=\frac{B_1}{X(1-X)}
   +\sum_{p=2}^r\frac{A_p}{X^p}
   +\sum_{p=2}^s\frac{B_p}{(1-X)^p}
   +\sum_\alpha C_\alpha
      \left(\frac1{X-\alpha}-\frac1X\right).
\end{equation}
The first term is invariant under $X\mapsto1-X$. The next two sums
contribute nothing to the coefficient of $X^{-1}$ either before or
after this substitution.

Consider the pole $\alpha$ arising from $1-ux_j$. For $X=x_j$ we
have $\alpha=1/u$ and $C_\alpha=C(u)$ by \eqref{refl:eq:pole-powers},
since $x_j-1/u=-(1-ux_j)/u$. For $X=x_i$ we use
$u-1/x_j=(u/x_j)(x_j-1/u)$ to obtain
\[
 \left.\bigl((u-1/x_j)R\bigr)\right|_{u=1/x_j}
 =\frac1{x_j^2}C(1/x_j)
 =\frac{x_j^{m-2}N(1/x_j)}{(x_j-1)^m}.
\]
This is $C_\alpha$ for $u=x_i$ and $-C_\alpha$ for $u=1-x_i$.
The numerator on the right is again a polynomial of degree at most
$m-2$.

Let $z$ be the variable among $x_i,x_j$ other than $X$.
In either case $C_\alpha$ is of the form $N(z)/(1-z)^m$ or
$N(1-z)/z^m$ for some polynomial $N$ of degree at most $m-2$.
In particular,
\[
 [z^{-1}]\frac{N(z)}{(1-z)^m}=0,\qquad
 [z^{-1}]\frac{N(1-z)}{z^m}=[z^{m-1}]N(1-z)=0.
\]

It remains to see why this suffices in either order of expansion.
Writing $\alpha=\alpha(z)$, we have one of the two expansions
\[
 \frac1{X-\alpha(z)}
 =-\sum_{p\ge0}\frac{X^p}{\alpha(z)^{p+1}}
 \qquad\text{or}\qquad
 \frac1{X-\alpha(z)}
 =\sum_{p\ge0}\frac{\alpha(z)^p}{X^{p+1}}.
\]
The second occurs precisely when we expand in $z$ before $X$ and
$\alpha(z)$ has a zero at $z=0$. The coefficient of $X^{-1}$ is
$0$ in the first expansion and $1$ in the second. Since
$[z^{-1}]C_\alpha=0$, it follows that
\[
 [X^{-1}z^{-1}]\,\frac{C_\alpha}{X-\alpha(z)}
 =[X^{-1}z^{-1}]\,\frac{C_\alpha}{X}=0.
\]
After reflection the two denominators become $-(X-(1-\alpha(z)))$
and $1-X$, respectively, so that the same argument applies.
Thus only the first term in \eqref{refl:eq:partial-fractions} can
contribute to the coefficient of $x_1^{-1}\cdots x_k^{-1}$.

We may also reflect any of the other variables in
\eqref{refl:eq:partial-fractions} before expanding. Indeed, reflecting
$z$ replaces $\alpha(z)$ by $\alpha(1-z)$ and interchanges the two
forms of $C_\alpha$. In this summand the remaining variables occur
only in the coefficients of $N$. Thus we may apply the argument
successively to all variables to be reflected.

Finally, in the original denominator all factors other than powers
of the $x_i$ have constant term one. The coefficient in question is
thus independent of the order of expansion before reflection, and
hence also afterwards. A permutation merely permutes the variables
and their order of expansion, leaving $x_1^{-1}\cdots x_k^{-1}$
unchanged.
\end{proof}

\Needspace{8\baselineskip}
\subsection{The AST and ASM expressions}
We verify the two conditions of Lemma~\ref{lem:reflection-criterion}
simultaneously for \eqref{refl:eq:J-AST} and \eqref{refl:eq:J-ASM}.
For related calculations in the enumeration of Gog and Magog
trapezoids see
\cite[Subsubsublemmas~1.3.1.2 and~1.4.1.2]{Zeilberger}.

\begin{proof}[Proof of Theorem~\ref{thm:weighted-reflection}]
The assertion is immediate for $k=0$. Let $k\ge1$ and fix $j$,
$1\le j\le k$. In \eqref{refl:eq:J-AST}, the factor $1-2x_j$
and the $k-1$ differences involving $y_j$ contribute $1+2(k-1)$
to the degree of the numerator in $x_j$. In \eqref{refl:eq:J-ASM}
we have in addition
\[
 \deg_{x_j}\Phi_{k,2}(\mathbf y)
 \le 2\left\lfloor\frac{k-1}{2}\right\rfloor\le k-1
\]
by \eqref{alg:eq:omega-zero-degree}. On the other hand, there are
$k-1$ additional linear factors involving $x_j$ in the denominator
of \eqref{refl:eq:J-ASM}. Since the powers of $x_j$ and $1-x_j$
in either denominator have sum at least $2n+2$, the degree of the
numerator minus that of the denominator is at most
\[
 (n-k)+1+2(k-1)-(k-1)-(2n+2)=-n-2
\]
in both cases. This proves \textup{(i)} and settles the case $k=1$.

For \textup{(ii)}, let $1\le i<j\le k$. In \eqref{refl:eq:J-AST}
we have to consider $u=x_i$, whereas in \eqref{refl:eq:J-ASM} we
have to consider both $u=x_i$ and $u=1-x_i$. We cancel the factor
$1-ux_j$ as in \eqref{refl:eq:pole-powers} and put $x_j=1/u$.
In all three cases we have
\[
 y_i=u(1-u),\qquad y_j=-\frac{1-u}{u^2},\qquad
 y_iy_j=-\frac{(1-u)^2}{u}.
\]
Factors independent of $u$ may be absorbed into the coefficients
of the polynomial in \eqref{refl:eq:pole-powers}.

\par\smallskip\noindent\textit{The factors involving a third variable.}\quad
Since $1-ux_j$ is one of the four factors of $Q_{ij}$ in
\eqref{eq:pair-orbit}, we have $Q_{ij}=0$ at $x_j=1/u$.
By symmetry, we may apply Lemma~\ref{lem:omega-specialization}
to $y_i$ and $y_j$ in \eqref{refl:eq:J-ASM}. Thus, at this
specialization,
\[
 \Phi_{k,2}(\mathbf y)
 =\Phi_{k-2,2}(y_1,\ldots,\widehat{y_i},\ldots,\widehat{y_j},\ldots,y_k)
  \prod\limits_{\substack{1\le q\le k\\q\ne i,j}}(1-y_iy_jy_q).
\]
Here the hats indicate that the corresponding arguments are omitted.

For $1\le q\le k$ with $q\ne i,j$, put $z=x_q$.
The Vandermonde contributes, up to sign, $(y_i-y_q)(y_j-y_q)$
for the two pairs $i,q$ and $j,q$. We have
\begin{align*}
 u^2(y_i-y_q)(y_j-y_q)
 &=(u-z)(1-u-z)\bigl(u-1-u^2z(1-z)\bigr)\\
 &=(u-z)(u+z-1)(1-uz)(1-u(1-z)).
\end{align*}
The additional factor in the ASM numerator gives
\[
 u(1-y_iy_jy_q)
 =u+(1-u)^2z(1-z)
 =(1-(1-u)z)(1-(1-u)(1-z)).
\]
We claim that in both cases the denominator factors belonging to
the two pairs cancel all but two of the linear factors in $u$,
leaving their product divided by $u$.

Indeed, in \eqref{refl:eq:J-AST} we divide by
\[
 (1-uz)(1-z/u)=\frac{(1-uz)(u-z)}u,
\]
leaving $(u+z-1)(1-u(1-z))/u$.

In \eqref{refl:eq:J-ASM}, suppose first that $q<j$. The factors
belonging to $q,j$ are
\[
 (1-z/u)(1-(1-z)/u)=\frac{(u-z)(u+z-1)}{u^2}.
\]
Thus the product of the remaining linear factors is
\[
 (1-uz)(1-u(1-z))(1-(1-u)z)(1-(1-u)(1-z)).
\]
If $q<i$, we divide by $(1-x_i z)(1-x_i(1-z))$, which cancels
the first two or the last two factors according as $x_i=u$ or
$x_i=1-u$. If $i<q<j$, we divide by
$(1-uz)(1-(1-u)z)$, which cancels the first and third factors.

Finally, if $j<q$, the two pairs $i,q$ and $j,q$ give the denominator
\begin{align*}
 &(1-uz)(1-(1-u)z)(1-z/u)(1-(1-1/u)z)\\
 &\qquad=\frac{(1-uz)(1-(1-u)z)(u-z)(1-(1-u)(1-z))}{u^2}.
\end{align*}
This leaves the same two factors as in \eqref{refl:eq:J-AST}.
Thus in each case the contribution of $x_q$ is $p_q(u)/u$,
where $p_q(u)$ is a polynomial of degree at most two.

\par\smallskip\noindent\textit{The factors belonging to $i$ and $j$.}\quad
We have
\[
 y_i-y_j=u(1-u)+\frac{1-u}{u^2}
 =\frac{(1-u)(1+u^3)}{u^2}.
\]
In \eqref{refl:eq:J-AST}, including the factor $-1/u$ from
\eqref{refl:eq:pole-powers}, we obtain
\[
 -\frac1u(1-2u)(1-2/u)(y_i-y_j)
 =\frac{(2u-1)(u-2)(1-u)(1+u^3)}{u^4}.
\]
In \eqref{refl:eq:J-ASM} we must also divide by $1-(1-u)/u=(2u-1)/u$.
This gives
\[
 -\frac1u\frac{(1-2x_i)(1-2/u)(y_i-y_j)}{1-(1-u)/u}
 =\frac{1-2x_i}{1-2u}\,\frac{(u-2)(1-u)(1+u^3)}{u^3}.
\]
The first quotient on the right is $1$ or $-1$ according as
$x_i=u$ or $x_i=1-u$. With common denominator $u^4$, the numerator
in either calculation has degree at most six.

We next show that the powers of $x_i$, $1-x_i$, $x_j$ and $1-x_j$
in the denominator contribute a factor of the form
\[
 \pm\frac{u^a}{(1-u)^{a+b}},\qquad a,b\ge n+2.
\]
For \eqref{refl:eq:J-AST} we obtain
\[
 \frac{1}{u^{n+k-i}(1-u)^{n+k+1}}\,
 \frac{u^{n+k-j}}{(1-1/u)^{n+k+1}}
 =(-1)^{n+k+1}\frac{u^{n+k+i-j+1}}{(1-u)^{2n+2k+2}}.
\]
Thus $a=n+k+i-j+1$ and $b=n+k+j-i+1$.
For \eqref{refl:eq:J-ASM}, using $y_iy_j=-(1-u)^2/u$, we obtain
\[
 \frac{1}{(y_iy_j)^{n+1}(1-x_i)^i(1-1/u)^j}
 =(-1)^{n+j+1}\frac{u^{n+j+1}}{(1-u)^{2n+j+2}(1-x_i)^i}.
\]
Consequently $a=n+j+1$ if $x_i=u$ and $a=n+j-i+1$ if $x_i=1-u$,
while $b=n+i+1$ in both cases. The asserted inequalities now
follow from $1\le i<j\le k$.

\par\smallskip\noindent\textit{The degree of the numerator.}\quad
It remains to take $P$ into account. A monomial $x_i^p x_j^r$,
$0\le p,r\le n-k$, becomes $u^{p-r}$ or $(1-u)^pu^{-r}$.
Hence $u^{n-k}P(x_1,\ldots,x_k)$ is a polynomial in $u$ of degree
at most $2(n-k)$ after the substitution.

Combining the factors, we obtain
\[
 C(u)=\frac{u^a}{(1-u)^{a+b}}\,
      \frac{M(u)}{u^4\,u^{k-2}\,u^{n-k}}
     =\frac{u^{a-n-2}M(u)}{(1-u)^{a+b}}.
\]
The pair $i,j$ contributes at most six to the degree of $M$,
each of the $k-2$ polynomials $p_q$ at most two, and $P$ at most
$2(n-k)$. Thus
\[
 \deg M\le 6+2(k-2)+2(n-k)=2n+2.
\]
Since $a\ge n+2$, the numerator is a polynomial, and since $b\ge n+2$,
\[
 \deg\bigl(u^{a-n-2}M(u)\bigr)\le a-n-2+2n+2=a+n\le a+b-2.
\]
This proves \textup{(ii)} and hence the theorem.
\end{proof}

We now derive the counting formulas used in Section~\ref{sec:comparison}.

\section{The AST constant term}\label{sec:ast-reduction}
To prove part~\textup{(i)} of Proposition~\ref{prop:reduced-constant-terms},
we pass from the $n-1$ columns selected in the author's determinantal formula
to the $k$ columns omitted there.

\subsection{A determinantal formula for alternating sign pentagons}\label{sub:gangl}
In the range \eqref{eq:reduced-admissible}, put
\[
 p=n-1,\qquad k=n-r-1,\qquad d=k-l,\qquad N=p+k-1.
\]
Since $N=2n-3-r$, the triangles in $\AST_n(l,r)$ are precisely
the $(n,l,N)$-alternating sign pentagons introduced by the author
in~\cite[Definition~2.2]{Gangl}.
Summing over all values of the statistic $\rho$ amounts to
setting $t=1$ in the determinant sum of \cite[Theorem~3.3]{Gangl}.
By Pascal's identity this gives
\begin{equation}\label{eq:gangl-minors}
 \#\AST_n(l,r)=
 \sum\limits_{\substack{I\subseteq\{0,\ldots,N\}\\ |I|=p}}
 \det\limits_{\substack{0\le j<p\\a\in I}}
 \left(\binom{j+1}{a-j}-\binom{j+1}{3p+d-1-j-a}\right).
\end{equation}
Here we have transposed the determinants and numbered rows and
columns from zero. We take the columns in increasing order and
set $\binom{a}{b}=0$ for $a\ge0$ unless $0\le b\le a$.

By symmetry of the second binomial coefficient in
\eqref{eq:gangl-minors}, we have
\begin{align*}
 \binom{j+1}{a-j}-\binom{j+1}{3p+d-1-j-a}
 &=\binom{j+1}{a-j}-\binom{j+1}{a-j-3(p-j)-d+2}\\
 &=[z^{a-j}](1+z)^{j+1}\left(1-z^{3(p-j)+d-2}\right)\\
 &=[z^a](1+z)\bigl(z(1+z)\bigr)^j
                \left(1-z^{3(p-j)+d-2}\right).
\end{align*}

\subsection{A constant term transformation by complementary minors}
\label{sub:ast-transform}
We shall replace each minor of order $p$ in \eqref{eq:gangl-minors}
by a minor of order $k$. For the application to ASMs in
Section~\ref{sec:asm-reduction} we multiply the generating functions
in Section~\ref{sub:gangl} by a common factor $F(z)$. For ASTs we take
$F(z)=1$.

Let $p,k\ge1$ and $0\le d\le k$ be integers, and put $N=p+k-1$.
Let $F(z)$ be a power series over a field of characteristic zero
with $F(0)\ne0$. For $0\le j<p$ and $0\le i<k$ set
\begin{equation}\label{eq:ct-minor-series}
 \begin{aligned}
 f_j(z)&=(1+z)F(z)\bigl(z(1+z)\bigr)^j
             \left(1-z^{3(p-j)+d-2}\right),\\
 g_i(x)&=\frac{(1-2x)y^i}{(1-x)^{p+k+1}F(-x)}
 \begin{cases}
  \phi_{3(k-i)-d}(y),&i<k-d,\\
  1,&i\ge k-d,
 \end{cases}
 \end{aligned}
\end{equation}
where $y=x(1-x)$. Let $C$ and $D$ be the matrices with entries
\[
 C_{j,a}=[z^a]f_j(z),\qquad D_{i,a}=[x^a]g_i(x)
 \qquad(0\le a\le N).
\]
We write $C_I$ and $D_J$ for the submatrices formed by the columns
indexed by $I$ and $J$, respectively, taken in increasing order.

\Needspace{8\baselineskip}
\begin{lemma}[Complementary minors]\label{lem:ct-complement-minors}
Let $I$ be a $p$-element subset of $\{0,\ldots,N\}$ and put
\[
 J=\{N-a:0\le a\le N,\ a\notin I\}.
\]
Then
\begin{equation}\label{eq:ct-complement-minors}
 \det C_I=F(0)^{p+k}\det D_J.
\end{equation}
\end{lemma}

\begin{proof}
We first establish the orthogonality relation
\begin{equation}\label{eq:ct-orthogonal}
 [x^N]f_j(-x)g_i(x)=0
 \qquad(0\le i<k,\ 0\le j<p).
\end{equation}
For fixed $i,j$ put
\[
 h=N-i-j,\qquad s=3(p-j)+d-2,\qquad
 m=\begin{cases}
  3(k-i)-d,&i<k-d,\\
  1,&i\ge k-d.
 \end{cases}
\]
Since $\phi_1(y)=1$, we may use $\phi_m(y)$ in both cases in the
definition of $g_i(x)$. Cancelling the factors $F(-x)$ and applying
the Binet formula \eqref{alg:eq:Binet}, we obtain
\begin{equation}\label{eq:ct-orthogonal-binet}
 \begin{aligned}
 (-1)^j[x^N]f_j(-x)g_i(x)
 &=[x^h]\frac{(1-2x)\phi_m(x(1-x))}{(1-x)^{h+1}}
                \bigl(1-(-x)^s\bigr)\\
 &=[x^h]\frac{(1-x)^m-x^m}{(1-x)^{h+1}}
                \bigl(1-(-x)^s\bigr).
 \end{aligned}
\end{equation}
Suppose first that $m\le h$. If $i<k-d$, then $m+s=3h+1$
and hence $s>h$. For $i\ge k-d$ we have
\[
 s-h=2(p-j)+i+d-k-1\ge1.
\]
Thus $(-x)^s$ does not contribute to the coefficient in
\eqref{eq:ct-orthogonal-binet}, and we obtain
\begin{align*}
 (-1)^j[x^N]f_j(-x)g_i(x)
 &=[x^h]\frac{1}{(1-x)^{h+1-m}}
    -[x^{h-m}]\frac{1}{(1-x)^{h+1}}\\
 &=\binom{2h-m}{h}-\binom{2h-m}{h-m}=0.
\end{align*}

If $m>h$, then $i<k-d$ since $h\ge1$. From $m+s=3h+1$ we
obtain $m-h-1=2h-s$. This time $x^m$ does not contribute, so that
\begin{align*}
 (-1)^j[x^N]f_j(-x)g_i(x)
 &=[x^h](1-x)^{2h-s}\bigl(1-(-x)^s\bigr)\\
 &=(-1)^h\left(\binom{2h-s}{h}-\binom{2h-s}{h-s}\right)=0.
\end{align*}
In either case \eqref{eq:ct-orthogonal} follows by symmetry of
the binomial coefficients.

To pass to the complementary minors, we reverse the order of the
columns of $D$ and change the sign of every other column. More
precisely, let
\[
 H_{i,a}=(-1)^{N-a}D_{i,N-a}
 \qquad(0\le i<k,\ 0\le a\le N).
\]
By \eqref{eq:ct-orthogonal} we have
\[
 (HC^{\mathsf T})_{i,j}
 =\sum\limits_{a=0}^N(-1)^{N-a}D_{i,N-a}C_{j,a}
 =(-1)^N[x^N]f_j(-x)g_i(x)=0.
\]

Write $J=\{b_1<\cdots<b_k\}$ and let $e_a$ denote the unit column
vector with a one in row $a$, the rows being numbered from $0$ to $N$.
Adjoin $k$ columns to $C^{\mathsf T}$ to obtain the square matrix
\[
 A_J=\begin{pmatrix}
 C^{\mathsf T}&(-1)^{b_1}e_{N-b_1}&\cdots&(-1)^{b_k}e_{N-b_k}
 \end{pmatrix}.
\]
Expanding successively along the last column gives $\det A_J=\det C_I$.
Indeed, when we expand along the column containing $(-1)^{b_j}$
we have already deleted $k-j$ rows above this entry. Its row and
column indices are therefore $N-b_j-(k-j)$ and $N-(k-j)$,
respectively, so that the cofactor sign is $(-1)^{b_j}$.

Put $I_0=\{0,\ldots,p-1\}$ and $J_0=\{0,\ldots,k-1\}$. Let $B$ be
the matrix obtained from the identity matrix of order $p+k$ by
replacing its last $k$ rows by the rows of $H$. Since
$HC^{\mathsf T}=0$ and $(-1)^bHe_{N-b}$ is column $b$ of $D$, we have
\[
 BA_J=\begin{pmatrix}
 C_{I_0}^{\mathsf T}&*\\
 0&D_J
 \end{pmatrix}.
\]
Taking determinants gives
\[
 \det B\det C_I=\det C_{I_0}\det D_J.
\]
The terms of lowest degree in $f_j(z)$ and $g_i(x)$ are $F(0)z^j$
and $x^i/F(0)$, respectively. Thus $C_{I_0}$ and $D_{J_0}$ are
upper triangular with determinants $F(0)^p$ and $F(0)^{-k}$,
respectively. Taking $I=I_0$, whence $J=J_0$, we obtain
$\det B=\det D_{J_0}=F(0)^{-k}$. This proves
\eqref{eq:ct-complement-minors}.
\end{proof}

To sum \eqref{eq:ct-complement-minors} over $I$, we use Littlewood's
identity in alternant form. Recall that for Laurent series $F$ and $G$
in $\mathbf z=(z_1,\ldots,z_m)$ with exponents bounded below in each
variable and $F$ alternating, we have
\begin{equation}\label{eq:ct-antisym}
 \frac1{m!}\CT_{\mathbf z}\left[
 F(\mathbf z)\ASym_{\mathbf z}\left[G(\mathbf z)\right]\right]
 =\CT_{\mathbf z}\left[F(\mathbf z)G(\mathbf z)\right].
\end{equation}
Indeed, the sign arising from $F$ on permuting the variables cancels
the sign of the permutation. The same holds for the coefficient
of $z_1^N\cdots z_m^N$.

For power series $F_0(z),\ldots,F_{m-1}(z)$ and $N\ge m-1$, we have
\begin{equation}\label{eq:det-coeff-pair}
 \frac1{m!}[z_1^N\cdots z_m^N]\,
 \frac{\prod\limits_{1\le i<j\le m}(z_i-z_j)}
 {\prod\limits_{i=1}^m(1-z_i)\prod\limits_{1\le i<j\le m}(1-z_iz_j)}
 \det\limits_{\substack{1\le i\le m\\0\le j<m}}\bigl(F_j(z_i)\bigr)
 =\sum\limits_{|I|=m}
 \det\limits_{\substack{0\le j<m\\a\in I}}
 \bigl([z^a]F_j(z)\bigr).
\end{equation}
Here $I$ runs through the $m$-subsets of $\{0,\ldots,N\}$.
By \cite[Introduction]{FischerBounded} we have
\[
 \frac{\prod\limits_{1\le i<j\le m}(z_i-z_j)}
 {\prod\limits_{i=1}^m(1-z_i)\prod\limits_{1\le i<j\le m}(1-z_iz_j)}
 =\sum\limits_{q_1>\cdots>q_m\ge0}
  \det\limits_{1\le i,j\le m}\bigl(z_i^{q_j}\bigr).
\]
By \eqref{eq:ct-antisym}, the summand indexed by
$q_1>\cdots>q_m\ge0$ contributes
\[
 [z_1^N\cdots z_m^N]\,
 \det\limits_{\substack{1\le i\le m\\0\le j<m}}\bigl(F_j(z_i)\bigr)
 \prod\limits_{i=1}^m z_i^{q_i}
 =\det\limits_{\substack{0\le j<m\\1\le i\le m}}
 \bigl([z^{N-q_i}]F_j(z)\bigr).
\]
Only terms with $q_1\le N$ contribute. The sets
$\{N-q_1,\ldots,N-q_m\}$ thus run through the $m$-subsets of
$\{0,\ldots,N\}$, as required.

\Needspace{14\baselineskip}
\begin{proposition}[Constant term transformation]\label{prop:ct-complement}
With the notation of Lemma~\ref{lem:ct-complement-minors}, the sum
\begin{equation}\label{eq:ct-selected-minors}
 \sum\limits_{\substack{I\subseteq\{0,\ldots,N\}\\ |I|=p}}
 \det C_I
\end{equation}
is equal to each of the two constant terms
\begin{equation}\label{eq:ct-complement-input}
 \frac1{p!}\CT_{z_1,\ldots,z_p}\left[
 \frac{\prod\limits_{1\le i<j\le p}(z_i-z_j)}
 {\prod\limits_{i=1}^p z_i^N(1-z_i)
  \prod\limits_{1\le i<j\le p}(1-z_iz_j)}
 \det\limits_{\substack{1\le i\le p\\0\le j<p}}
 \bigl(f_j(z_i)\bigr)\right]
\end{equation}
and
\begin{equation}\label{eq:ct-complement-output}
 \frac{F(0)^{p+k}}{k!}\CT_{x_1,\ldots,x_k}\left[
 \frac{\Phi_{k,d}(\mathbf y)\prod\limits_{i=1}^k(1-2x_i)
       \prod\limits_{1\le i<j\le k}(x_j-x_i)(y_i-y_j)}
      {\prod\limits_{i=1}^k x_i^N(1-x_i)^{p+k+2}F(-x_i)
       \prod\limits_{1\le i<j\le k}(1-x_ix_j)}\right],
\end{equation}
where $\mathbf y=(y_1,\ldots,y_k)$ and $y_i=x_i(1-x_i)$.
\end{proposition}

\begin{proof}
The equality of \eqref{eq:ct-selected-minors} and
\eqref{eq:ct-complement-input} follows from \eqref{eq:det-coeff-pair}
applied to $f_0,\ldots,f_{p-1}$. Since the map $I\mapsto J$ in
Lemma~\ref{lem:ct-complement-minors} is a bijection between the
$p$-subsets and the $k$-subsets of $\{0,\ldots,N\}$, we have
\[
 \sum\limits_{|I|=p}\det C_I
 =F(0)^{p+k}\sum\limits_{|J|=k}\det D_J.
\]
Applying \eqref{eq:det-coeff-pair} to $g_0,\ldots,g_{k-1}$, we
take the common factor out of each row of the determinant. By
\eqref{eq:ct-minor-series} and \eqref{eq:boundary-H} we obtain
\[
 \det\limits_{\substack{1\le i\le k\\0\le j<k}}\bigl(g_j(x_i)\bigr)
 =\prod\limits_{i=1}^k\frac{1-2x_i}{(1-x_i)^{p+k+1}F(-x_i)}
  \prod\limits_{1\le i<j\le k}(y_j-y_i)\,\Phi_{k,d}(\mathbf y).
\]
Since $(x_i-x_j)(y_j-y_i)=(x_j-x_i)(y_i-y_j)$, this gives
\eqref{eq:ct-complement-output}.
\end{proof}

\Needspace{8\baselineskip}
\subsection{The reduced AST constant term}
We apply Proposition~\ref{prop:ct-complement} with $p=n-1$,
$d=k-l$ and $F(z)=1$. By the calculation in Section~\ref{sub:gangl},
the sum \eqref{eq:ct-selected-minors} is then precisely the determinant sum
\eqref{eq:gangl-minors}. Hence $\#\AST_n(l,r)$ is given by
\eqref{eq:ct-complement-output}.

It remains to account for the unequal powers of the $x_i$ in
\eqref{eq:ast-weighted}. We write
\[
 \prod\limits_{1\le i<j\le k}(x_j-x_i)
 =\ASym_{x_1,\ldots,x_k}\left[\prod\limits_{i=1}^k x_i^{i-1}\right].
\]
The remaining factor in \eqref{eq:ct-complement-output} is
alternating in $x_1,\ldots,x_k$ on account of
$\prod\limits_{1\le i<j\le k}(y_i-y_j)$. By \eqref{eq:ct-antisym}
we may therefore omit the antisymmetrizer together with the
factor $1/k!$. Since
\[
 \frac{x_i^{i-1}}{x_i^N}=\frac1{x_i^{n+k-i-1}},
 \qquad p+k+2=n+k+1,
\]
we obtain
\begin{equation*}
 \#\AST_n\left(l,r\right)=\CT_{x_1,\ldots,x_k}\left[
 \frac{\Phi_{k,k-l}\left(y_1,\ldots,y_k\right)\prod\limits_{i=1}^k\left(1-2x_i\right)
       \prod\limits_{1\le i<j\le k}\left(y_i-y_j\right)}
      {\prod\limits_{i=1}^k x_i^{n+k-i-1}\left(1-x_i\right)^{n+k+1}
       \prod\limits_{1\le i<j\le k}\left(1-x_ix_j\right)}\right],
\end{equation*}
which is \eqref{eq:ast-weighted}.

\section{The ASM constant term}\label{sec:asm-reduction}
To prove part~\textup{(ii)} of Proposition~\ref{prop:reduced-constant-terms},
we apply Proposition~\ref{prop:ct-complement} to the last $r+1$ variables
in Fischer's constant term formula. Cauchy's determinant then allows us
to take the constant term in the first $k$ variables.

\subsection{Fischer's constant term formula}
In the range \eqref{eq:reduced-admissible}, put
\[
 k=n-r-1,\qquad p=r+1,\qquad N=p+k-1=n-1.
\]
Reflect the ASM in its horizontal axis and form the corresponding
monotone triangle with bottom row $1,\ldots,n$. Row $n-t$ lists the
columns in which the first $t$ entries of the original ASM sum to zero.
Thus the prescribed zero corners amount to requiring that row $n-t$
begin with $1,\ldots,l+1-t$ for $1\le t\le l$ and end with
$k+1+t,\ldots,n$ for $1\le t\le r$.

On the first $l$ northeast diagonals and the last $p$ southeast
diagonals, counted from the left, we retain only the uppermost of
the prescribed copies of each bottom entry. In the notation of
\cite[Corollary~6]{Fischer} this gives
\[
 \mathbf s=(l,l-1,\ldots,1),\qquad \mathbf t=(0,1,\ldots,r),
 \qquad b_i=i\quad(1\le i\le n).
\]
Conversely, we complete each row uniquely by adjoining consecutive
integers at either end. Interlacing with the row below ensures strict
increase next to the retained entries. Since $l+p\le n$, Fischer's
formula with $u=v=1$ gives
\begin{multline}\label{eq:mt-source}
 \#\ASM_n(l,r)=(-1)^{\binom{l+1}{2}}
 \CT_{x_1,\ldots,x_n}\splitdelimited{\left[}{
 \prod\limits_{1\le i<j\le n}(x_i-x_j)(1+x_j+x_ix_j)}{
 \times\prod\limits_{i=1}^{l}\frac{(1+x_i)^i}{x_i^{n-l+i-2}}
 \prod\limits_{i=l+1}^{k}\frac{(1+x_i)^i}{x_i^{n-1}}
 \prod\limits_{i=k+1}^{n}\frac{(1+x_i)^{k+1}}{x_i^{n+k-i}}
 }{\right]}.
\end{multline}

\subsection{The constant term in the last $p$ variables}
In \eqref{eq:mt-source} put
\[
 x_{k+1-i}=z_i\quad(1\le i\le k),\qquad
 x_{k+j}=u_j\quad(1\le j\le p).
\]
We reverse the order of the first $k$ variables in view of
Cauchy's determinant identity below. The factors involving only
the $z_i$ are now
\[
 \prod\limits_{i=1}^l z_{k-l+i}^i
 \prod\limits_{i=1}^k\frac{(1+z_i)^{k+1-i}}{z_i^{n-1}}
 \prod\limits_{1\le i<j\le k}(z_j-z_i)(1+z_i+z_iz_j).
\]
Here we have replaced $(i,j)$ by $(k+1-j,k+1-i)$ in the product
over pairs. Collecting the factors involving $u_j$ but no other
$u_i$, we obtain
\[
 \frac{(1+u_j)^{k+1}}{u_j^{n-j}}
 \prod\limits_{i=1}^k(z_i-u_j)(1+u_j+z_iu_j)
 =\frac{(1+u_j)F(u_j)}{u_j^{n-1}}\,u_j^{j-1},
\]
where
\[
 F(u)=(1+u)^k\prod\limits_{i=1}^k(z_i-u)(1+u+z_iu).
\]
It remains to evaluate
\[
 \CT_{u_1,\ldots,u_p}\left[
 \prod\limits_{i=1}^p\frac{(1+u_i)F(u_i)}{u_i^{n-1}}
 \prod\limits_{1\le i<j\le p}(u_i-u_j)
 \prod\limits_{i=1}^p u_i^{i-1}
 \prod\limits_{1\le i<j\le p}(1+u_j+u_iu_j)\right].
\]
The first product is symmetric in $u_1,\ldots,u_p$ and the second
is alternating. By \eqref{eq:ct-antisym} we may antisymmetrize the
remaining expression and divide by $p!$.

We use Fischer's bounded Littlewood identity
\cite[Corollary~1.2]{FischerBounded} with $w=0$, in the form given
in \cite[Lemma~3.4]{Gangl}. We take the upper bound to be $p-1$,
so that the sum inside the antisymmetrizer reduces to the term
indexed by $(0,1,\ldots,p-1)$. Writing $\mathbf u=(u_1,\ldots,u_p)$,
we obtain
\begin{equation}\label{eq:bounded-columns}
 \ASym_{\mathbf u}\left[
 \prod\limits_{i=1}^p u_i^{i-1}
 \prod\limits_{1\le i<j\le p}(1+u_j+u_iu_j)\right]
 =\frac{\det\limits_{\substack{1\le i\le p\\0\le j<p}}
 \left(\bigl(u_i(1+u_i)\bigr)^j\bigl(1-u_i^{3(p-j)-2}\bigr)\right)}
 {\prod\limits_{i=1}^p(1-u_i)\prod\limits_{1\le i<j\le p}(1-u_iu_j)}.
\end{equation}
Multiplying row $i$ of the determinant by $(1+u_i)F(u_i)$ gives
the entries
\[
 f_j(u_i)=(1+u_i)F(u_i)\bigl(u_i(1+u_i)\bigr)^j
                 \bigl(1-u_i^{3(p-j)-2}\bigr),\qquad 0\le j<p.
\]
We have thus obtained \eqref{eq:ct-complement-input} with $d=0$.
Since $F(0)=z_1\cdots z_k\ne0$, we may apply
Proposition~\ref{prop:ct-complement} over $\Q(z_1,\ldots,z_k)$.

\subsection{Cauchy's determinant and the reduced ASM constant term}
Write $\mathbf z=(z_1,\ldots,z_k)$.
For the new variables $x_1,\ldots,x_k$ in \eqref{eq:ct-complement-output}
put $y_i=x_i(1-x_i)$ and $\mathbf y=(y_1,\ldots,y_k)$. Since $p+k=n$,
\begin{align*}
 F(0)^{p+k}\prod\limits_{i=1}^k z_i^{1-n}
 &=(z_1\cdots z_k)^n\prod\limits_{i=1}^k z_i^{1-n}
 =\prod\limits_{i=1}^k z_i,\\
 F(-x_j)&=(1-x_j)^k\prod\limits_{i=1}^k(z_i+x_j)\bigl(1-(1+z_i)x_j\bigr).
\end{align*}
Cauchy's determinant identity \cite[equation~(1.1)]{IOTZ} combines
the two Vandermonde products with the factors $z_i+x_j$ in the
denominator. Multiplying row $i$ by $z_i$, we obtain
\[
 \frac{\prod\limits_{i=1}^k z_i
       \prod\limits_{1\le i<j\le k}(z_j-z_i)(x_j-x_i)}
      {\prod\limits_{1\le i,j\le k}(z_i+x_j)}
 =\det\limits_{1\le i,j\le k}\left(\frac{z_i}{z_i+x_j}\right).
\]
Substituting in \eqref{eq:ct-complement-output} and including the
remaining factors from \eqref{eq:mt-source} gives
\begin{multline}\label{eq:asm-cauchy-input}
 \#\ASM_n(l,r)=\frac{(-1)^{\binom{l+1}{2}}}{k!}
 \CT_{\mathbf z}[x_1^{n-1}\cdots x_k^{n-1}]
 \splitdelimited{\left[}{
 \frac{\Phi_{k,0}(\mathbf y)\prod\limits_{i=1}^k(1-2x_i)
               \prod\limits_{1\le i<j\le k}(y_i-y_j)}
 {\prod\limits_{i=1}^k(1-x_i)^{n+k+2}
               \prod\limits_{1\le i<j\le k}(1-x_ix_j)}}{
 \times\det\limits_{1\le i,j\le k}\left(\frac{z_i}{z_i+x_j}\right)
 \frac{\prod\limits_{i=1}^l z_{k-l+i}^i\prod\limits_{i=1}^k(1+z_i)^{k+1-i}
        \prod\limits_{1\le i<j\le k}(1+z_i+z_iz_j)}
       {\prod\limits_{1\le i,j\le k}\bigl(1-(1+z_i)x_j\bigr)}}{\right]}.
\end{multline}
Here we expand first in the $x_j$, using
\[
 \frac{z_i}{z_i+x_j}=\sum\limits_{q\ge0}(-x_j)^q z_i^{-q},\qquad
 \frac1{1-(1+z_i)x_j}=\sum\limits_{q\ge0}(1+z_i)^q x_j^q.
\]
Each coefficient is thus a Laurent polynomial in $z_1,\ldots,z_k$.

To take the constant term in these variables, we write
\[
 \det\limits_{1\le i,j\le k}\left(\frac{z_i}{z_i+x_j}\right)
 =\ASym_{x_1,\ldots,x_k}\left[\prod\limits_{i=1}^k
     \frac{z_i}{z_i+x_i}\right].
\]
In \eqref{eq:asm-cauchy-input} the fraction preceding the determinant
is alternating in $x_1,\ldots,x_k$, whereas the fraction following it
is symmetric in these variables. By \eqref{eq:ct-antisym} we may
therefore omit the antisymmetrizer together with the factor $1/k!$.

For any polynomial $P(z)$ we have, on expanding in powers of $x$,
\[
 \CT_z\left[\frac{z}{z+x}P(z)\right]
 =\sum\limits_{q\ge0}(-x)^q[z^q]P(z)=P(-x).
\]
The last fraction in \eqref{eq:asm-cauchy-input} is a power series
in the $x_j$ with polynomial coefficients in the $z_i$. Applying the
above identity coefficient by coefficient therefore amounts to
setting $z_i=-x_i$ in this fraction for $1\le i\le k$.

Since $\sum\limits_{i=1}^l i=\binom{l+1}{2}$, the signs cancel
and we obtain
\[
 (-1)^{\binom{l+1}{2}}
 \frac{\prod\limits_{i=1}^l(-x_{k-l+i})^i
       \prod\limits_{i=1}^k(1-x_i)^{k+1-i}}
      {\prod\limits_{i=1}^k(1-x_i)^{n+k+2}}
 =\frac{\prod\limits_{i=1}^l x_{k-l+i}^i}
       {\prod\limits_{i=1}^k(1-x_i)^{n+i+1}}.
\]
In the double product the factors with $i>j$ cancel, since
\[
 \left.
 \frac{\prod\limits_{1\le i<j\le k}(1+z_i+z_iz_j)}
      {\prod\limits_{1\le i,j\le k}\bigl(1-(1+z_i)x_j\bigr)}
 \right|_{z_i=-x_i}
 =\frac{\prod\limits_{1\le i<j\le k}\bigl(1-(1-x_j)x_i\bigr)}
       {\prod\limits_{1\le i,j\le k}\bigl(1-(1-x_i)x_j\bigr)}
 =\frac{1}{\prod\limits_{1\le i\le j\le k}\bigl(1-(1-x_i)x_j\bigr)}.
\]
For $i=j$ the denominator factor is $1-y_i$. By
\eqref{alg:eq:H-full-cut},
\[
 \frac{\Phi_{k,0}(\mathbf y)}{\prod\limits_{i=1}^k(1-y_i)}
 =\Phi_{k,2}(\mathbf y).
\]
Writing the coefficient of $x_1^{n-1}\cdots x_k^{n-1}$ as a
constant term, we obtain
\[
 \#\ASM_n(l,r)=\CT_{x_1,\ldots,x_k}\left[
 \frac{\Phi_{k,2}(\mathbf y)\prod\limits_{i=1}^k(1-2x_i)
          \prod\limits_{1\le i<j\le k}(y_i-y_j)\prod\limits_{i=1}^l x_{k-l+i}^i}
      {\prod\limits_{i=1}^k x_i^{n-1}(1-x_i)^{n+i+1}
       \prod\limits_{1\le i<j\le k}(1-x_ix_j)\bigl(1-(1-x_i)x_j\bigr)}\right],
\]
which is \eqref{eq:mt-weighted}. This completes the proof of
Proposition~\ref{prop:reduced-constant-terms}.

\section{Independent work}
The conjecture on the equinumerosity of Gog and Magog
pentagons~\cite[Conjecture~6.5]{Gangl} was proved independently by
Tom\'as Correia~\cite{Correia} and the author. On 12 December 2026,
Correia informed us by email of his proof. By that time, we had already
completed our proof and were revising the manuscript solely to improve
the exposition.

Both proofs are based on Zeilberger's proof of the equinumerosity
of Gog and Magog trapezoids~\cite[Lemma~1]{Zeilberger}.

\section{AI disclosure}
This project was conceived as a technically demanding continuation
of the author's thesis and earlier work on alternating sign pentagons and
Magog pentagons~\cite{Gangl}. By the time ChatGPT Astra was released,
we had drawn up a rough sketch of the proof presented here. Some
technical details remained to be worked out, but we were confident
that we could resolve them.

We believe that our proof is of pedagogical value. In particular,
the two applications of Lemma~\ref{lem:ct-complement-minors} illustrate
how one can pass from two rather different enumeration formulas to
constant terms in the same number of variables by taking
complementary minors.
We hope that this lemma will be of interest to the combinatorics
community and find further applications, especially in weighted
enumeration.

\Needspace{4\baselineskip}
We shared our ideas and our proof sketch with ChatGPT and developed
the manuscript over numerous sessions with ChatGPT Astra~6.0 and
ChatGPT Astra~6.2. ChatGPT Astra~6.0, Astra~6.2 and Sole~6.2 also
assisted us in writing the paper. We have verified the proof presented
here and take full responsibility for the content of the paper.

\section{Acknowledgements}
I am grateful to Ilse Fischer for many helpful discussions and for her
support throughout this project and in this new era of AI in mathematics.

\Needspace{10\baselineskip}
\bibliographystyle{asmrefs}
\bibliography{asm_ast24_alternative}
\end{document}